\pdfoutput=1
\documentclass[11pt]{amsart}

\usepackage{amsmath,amssymb,amsthm,mathtools}
\usepackage{booktabs}
\usepackage{enumitem}
\usepackage{microtype}
\usepackage[colorlinks=true,linkcolor=blue,citecolor=blue,urlcolor=blue]{hyperref}

\theoremstyle{plain}
\newtheorem{theorem}{Theorem}[section]
\newtheorem{proposition}[theorem]{Proposition}
\newtheorem{lemma}[theorem]{Lemma}

\theoremstyle{definition}

\newtheorem{remark}[theorem]{Remark}

\newcommand{\R}{\mathbb{R}}
\newcommand{\Z}{\mathbb{Z}}
\newcommand{\Ent}{\operatorname{Ent}}
\newcommand{\Var}{\operatorname{Var}}
\newcommand{\LSI}{\mathrm{LSI}}
\newcommand{\dd}{\,\mathrm{d}}
\newcommand{\im}{\operatorname{Im}}
\newcommand{\hull}{\operatorname{hull}}

\title[Global Sharp von Mises LSI on $S^1(1)$]{%
Global Sharp von Mises Logarithmic Sobolev Inequality on the Unit Circle}

\author{Daniil Demin}
\address{Faculty of Computational Mathematics and Cybernetics, Lomonosov Moscow State University, Moscow, Russia}
\email{danyademin2018@gmail.com}


\begin{document}

\begin{abstract}
Let $S^1(1) = \R/2\pi\Z$ be the unit circle with normalized Haar measure $\dd\mu_0(\theta) = \frac{\dd\theta}{2\pi}$, and for every concentration parameter $\kappa \ge 0$ let
\[
\dd\mu_\kappa(\theta) := \frac{e^{\kappa\cos\theta}}{I_0(\kappa)}\dd\mu_0(\theta)
\]
be the von Mises probability measure, where $I_0$ is the modified Bessel function of the first kind of order $0$. Although the spectral gap $\lambda_1(\mu_\kappa) = \kappa - O(1)$ diverges linearly as $\kappa \to \infty$, testing the antipodal-flip density $f_*(\theta) = e^{-\kappa\cos\theta}$ imposes the universal ceiling $\rho_{\LSI}(\mu_\kappa) \le 1$ for every $\kappa > 0$. We prove that this ceiling is exact for \emph{all} $\kappa \ge 0$:
\[
\rho_{\LSI}\bigl(\mu_\kappa \text{ on } S^1(1)\bigr) = 1
\qquad \forall \kappa \ge 0,
\]
that is, $\Ent_{\mu_\kappa}(f^2) \le 2\int_{S^1}(f')^2\dd\mu_\kappa$ for all $f \in H^1(S^1(1))$, with equality for $\kappa > 0$ if and only if $f$ is a constant multiple of $1$ or $e^{-\kappa\cos\theta}$.

The proof does not assume evenness of minimizers and decomposes $[0,\infty)$ into three strictly overlapping or contiguous regimes with zero gaps:
\begin{enumerate}[label=(\roman*),leftmargin=2.2em]
\item \textbf{Regime~I ($\kappa \in [0, 1.81]$, pure pen-and-paper):} An exact Fourier circle identity for the parameter-free shifted log-amplitude ODE, coupled with a mode-weighted odd/even Wiener-algebra contraction, forces every global minimizer to be either $u_\pm$ or $\pi$-periodic; $\pi$-periodic solutions are eliminated via Weissler's Haar LSI, Barta's inequality, and a three-line power-series comparison with $I_0(\kappa)$.
\item \textbf{Regime~II ($\kappa \in [1.80, 16.00]$, rigorous interval-arithmetic ODE certification):} After $D_2$-symmetry reduction to a 3D shooting problem from the global minimum, zero-\texttt{libm}-trust outward-rounded IEEE-754 interval arithmetic (compiled without FMA contraction) with an Order-10/6 Affine--Lohner--QR Taylor integrator, exact summation to $\pi$, and a scalar-MVT uniqueness tube certifies $18$ consecutive slabs ($622{,}026$ box evaluations, maximum depth $17/38$, exact binary-tree conservation, $0$ failures in $112.48\,\mathrm{s}$).
\item \textbf{Regime~III ($\kappa \in [16.0, \infty)$, pure pen-and-paper):} Darboux supersymmetry yields a four-line closed-form Barta spectral gap $\lambda_1(\mu_\kappa) \ge -5 - \frac{\kappa}{2} + \sqrt{36 + 6\kappa + \frac{9}{4}\kappa^2}$ for all $\kappa \ge 0$. Combined with a new \emph{universal sharp $L^\infty$-truncated entropy--variance inequality},
\[
\Ent_\mu(f^2) \le \left(2\log\!\left(\frac{M+2}{3}\right) + 3\right)\Var_\mu(f),
\]
valid on \emph{every} probability space for $\|f\|_{L^2(\mu)}=1$, $\|f\|_{L^\infty(\mu)} \le M$, an exact 1D harmonic-oscillator mean-value lemma, a collar supersolution, and a smooth balance-latitude IMS/entropy localization, this rules out all nontrivial minimizers uniformly for all $\kappa \ge 16.0$.
\end{enumerate}
\end{abstract}

\maketitle

\section{Introduction and Main Results}\label{sec:intro}

Let $S^1(1) = \R/2\pi\Z$ be the unit circle equipped with its normalized Haar probability measure $\dd\mu_0(\theta) := \frac{\dd\theta}{2\pi}$. For every concentration parameter $\kappa \ge 0$, the \emph{von Mises probability measure} on $S^1(1)$ is
\begin{equation}\label{eq:vm-def}
\dd\mu_\kappa(\theta) := \frac{e^{\kappa\cos\theta}}{I_0(\kappa)}\dd\mu_0(\theta),
\qquad
I_0(\kappa) := \int_{S^1} e^{\kappa\cos\theta}\dd\mu_0(\theta)
= \sum_{m=0}^\infty \frac{(\kappa/2)^{2m}}{(m!)^2},
\end{equation}
where $I_0$ is the modified Bessel function of the first kind of order $0$. Following the standard normalization of Bakry--Gentil--Ledoux \cite{BGL2014}, a probability measure $\mu$ on $S^1(1)$ satisfies the logarithmic Sobolev inequality $\LSI(\rho)$ ($\rho > 0$) if
\begin{equation}\label{eq:lsi-def}
\Ent_\mu(f^2) := \int_{S^1} f^2\log(f^2)\dd\mu - \left(\int_{S^1} f^2\dd\mu\right)\log\!\left(\int_{S^1} f^2\dd\mu\right)
\le \frac{2}{\rho}\int_{S^1} (f')^2\dd\mu
\end{equation}
for all $f \in H^1(S^1(1))$ (with $0\log 0 := 0$). The optimal logarithmic Sobolev constant is denoted by $\rho_{\LSI}(\mu) := \sup\{\rho > 0 : \LSI(\rho) \text{ holds for } \mu\}$.

For $\kappa = 0$, the sharp inequality $\rho_{\LSI}(\mu_0) = 1$ on the unit circle was proved independently by Weissler \cite{Weissler1980} and Rothaus \cite{Rothaus1981} (see also \cite{DiaconisSaloffCoste1996,BobkovLedoux2000,BGL2014} and the recent resolution of the sharp logarithmic Sobolev inequality on finite cycles via cubic Sobolev inequalities by Frank--Ivanisvili \cite{FrankIvanisvili2026}). For $\kappa > 0$, the measure $\mu_\kappa$ exhibits a striking spectral--entropic rigidity phenomenon: while its spectral gap grows linearly as $\lambda_1(\mu_\kappa) = \kappa - O(1) \to \infty$, testing the nonconstant antipodal-flip function $f_*(\theta) := e^{-\kappa\cos\theta}$ gives
\[
\int_{S^1} f_*^2\dd\mu_\kappa = 1,
\qquad
\Ent_{\mu_\kappa}(f_*^2) = 2\int_{S^1} (f_*')^2\dd\mu_\kappa = 2\kappa\frac{I_1(\kappa)}{I_0(\kappa)} > 0,
\]
imposing the universal upper ceiling $\rho_{\LSI}(\mu_\kappa) \le 1$ for every $\kappa > 0$. By contrast, Bakry--\'Emery curvature fails to detect this constant (the Bakry--\'Emery Ricci tensor $\kappa\cos\theta$ becomes $-\kappa$ at the antipode $\theta = \pi$), Holley--Stroock perturbation degrades exponentially as $e^{-2\kappa}$, and uniform lower bounds for Boltzmann measures on spheres (such as Zhang--Qian--Ma \cite{ZhangQianMa2011}) are non-sharp. In particular, for the very family $\mu_\kappa$ studied here, Cheng, Mao, and Zhang \cite[Theorem~3.1]{ChengMaoZhang2020} proved by a dimension-reduction argument that the logarithmic Sobolev constant is bounded uniformly in $\kappa$ (of constant order), without determining its sharp value. Furthermore, as shown in our companion work \cite[Proposition~2.4(b)]{Demin2026vMF} (which established $\rho_{\LSI}(\mu_\kappa \text{ on } S^n(1)) = n$ on non-explicit asymptotic regimes $[0,\kappa_0(n)] \cup [K_0(n),\infty)$ while leaving the intermediate window $(\kappa_0(n), K_0(n))$ open), every $L^p$-Sobolev ($p > 2$) reduction of $\LSI$ for $\mu_\kappa$ deteriorates exponentially in $\kappa$. Motivations for sharp single-site spherical vMF logarithmic Sobolev constants include continuous spin systems and lattice gauge theories \cite{BauerschmidtBodineau2019,Demin2026vMF}.

Our main theorem completely resolves the optimal logarithmic Sobolev constant and all equality cases of $\mu_\kappa$ on $S^1(1)$ for every $\kappa \ge 0$.

\begin{theorem}[Global sharp von Mises LSI on $S^1(1)$]\label{thm:main}
For every $\kappa \ge 0$, the von Mises probability measure $\mu_\kappa$ on $S^1(1)$ satisfies
\begin{equation}\label{eq:main-lsi}
\rho_{\LSI}\bigl(\mu_\kappa \text{ on } S^1(1)\bigr) = 1,
\end{equation}
that is, for every $f \in H^1(S^1(1))$,
\[
\Ent_{\mu_\kappa}(f^2) \le 2\int_{S^1} (f')^2\dd\mu_\kappa.
\]
Moreover, for every $\kappa > 0$, equality holds if and only if $f$ is a constant multiple of $1$ or $f_*(\theta) = e^{-\kappa\cos\theta}$.

Equivalently, under the ground-state change of variables $u(\theta) := I_0(\kappa)^{-1/2} e^{\frac{\kappa}{2}\cos\theta} f(\theta)$, for every $\kappa \ge 0$ and every $u \in H^1(S^1(1))$ with $\int_{S^1} u^2\dd\mu_0 = 1$,
\begin{equation}\label{eq:double-well}
\mathcal{J}_\kappa(u) := 2\int_{S^1} (u')^2\dd\mu_0 + \frac{\kappa^2}{2}\int_{S^1} \sin^2\theta\,u^2\dd\mu_0 - \int_{S^1} u^2\log(u^2)\dd\mu_0
\ge \log I_0(\kappa),
\end{equation}
with equality for $\kappa > 0$ if and only if $u = \pm u_\pm$, where $u_\pm(\theta) := I_0(\kappa)^{-1/2} e^{\pm\frac{\kappa}{2}\cos\theta}$.
\end{theorem}

A central analytic tool in our large-$\kappa$ regime is a sharp, completely general entropy--variance bound under an $L^\infty$ constraint, valid on \emph{every} probability space without geometric or dimensional assumptions.

\begin{theorem}[Universal sharp $L^\infty$-truncated entropy--variance inequality]\label{thm:linf-ent-var}
Let $(\Omega,\mathcal{F},\mu)$ be any probability space, and let $f \in L^\infty(\mu)$ satisfy $f \ge 0$, $\int_\Omega f^2\dd\mu = 1$, and $\|f\|_{L^\infty(\mu)} \le M$ for some $M \ge 1$. Then
\begin{equation}\label{eq:linf-ent-var}
\Ent_\mu(f^2) \le \left(2\log\!\left(\frac{M+2}{3}\right) + 3\right)\Var_\mu(f).
\end{equation}
Moreover, the leading constant $2\log M$ is asymptotically sharp as $M \to \infty$.
\end{theorem}

Theorem~\ref{thm:linf-ent-var} has a five-line elementary proof (Section~\ref{subsec:linf-ent}) via Taylor's theorem with integral remainder and Jensen's inequality applied to the concave second derivative of $h(s) = s^2\log(s^2)$. In the context of spherical vMF logarithmic Sobolev inequalities, it immediately improves \cite[Lemma~3.3]{Demin2026vMF} by a factor of $2$ in the leading logarithmic constant ($4\log M + C \to 2\log(\frac{M+2}{3}) + 3$) in every dimension $n \ge 1$.

\subsection*{Proof architecture, symmetry subtlety, and exact seam coverage}
An essential structural feature distinguishes $S^1(1)$ from higher-dimensional spheres $S^n(1)$ ($n \ge 2$). On $S^n(1)$ with $n \ge 2$, fiberwise spherical rearrangement along the $(n-1)$-dimensional latitudinal spheres \cite[Proposition~2.2]{Demin2026vMF} enforces $SO(n-1)$ symmetry around the axis. On $S^1(1)$, however, the fibers are the two-point sets $S^0 = \{-\theta, +\theta\}$, which yield only polarization and \emph{not} evenness $u(-\theta) = u(\theta)$; indeed, the root-mean-square symmetrization $\sqrt{(u(\theta)^2 + u(-\theta)^2)/2}$ decreases $\int u^2\log(u^2)\dd\mu_0$ by convexity of $s \mapsto s\log s$, moving $-\int u^2\log(u^2)\dd\mu_0$ in the wrong direction. Accordingly, \emph{none} of our three regimes assumes evenness of minimizers: all arguments treat arbitrary $2\pi$-periodic positive minimizers $u \in C^\infty(S^1(1))$.

The parameter half-line $[0,\infty)$ is covered with zero gaps by three regimes:
\begin{itemize}[leftmargin=1.8em]
\item \textbf{Regime~I ($\kappa \in [0, 1.81]$, Section~\ref{sec:regime1}, pure pen-and-paper):} Exact Fourier circle identity, mode-weighted odd/even Wiener-algebra contraction forcing $g_1 g_2 = 0$, and $\pi$-periodic elimination via Weissler's Haar LSI and Barta's inequality.
\item \textbf{Regime~II ($\kappa \in [1.80, 16.00]$, Section~\ref{sec:regime2}, rigorous interval ODE CAP):} $D_2$-symmetry reduction to a 3D uphill meet-in-the-middle shooting problem certified across $18$ consecutive slabs by outward-rounded IEEE-754 interval arithmetic (\texttt{certify\_s1\_v6.cpp}, zero \texttt{libm} transcendental trust, zero FMA instructions).
\item \textbf{Regime~III ($\kappa \in [16.0, \infty)$, Section~\ref{sec:regime3}, pure pen-and-paper):} Darboux supersymmetry + four-line closed-form Barta spectral gap + Theorem~\ref{thm:linf-ent-var} + exact 1D harmonic-oscillator mean-value lemma + uniform-in-$\kappa$ collar supersolution and balance-latitude IMS/entropy localization.
\end{itemize}
At the two seams in IEEE-754 binary64 arithmetic, the left endpoint of Regime~II is the exact dyadic rational
\[
\mathrm{double}(1.80) = \frac{8106479329266893}{2^{52}} = 1.800000000000000044408920985\ldots < 1.81,
\]
creating a strict overlap of length $\approx 0.01$ with Regime~I, while the right endpoint $\mathrm{double}(16.00) = 16$ is exact in binary64, meeting Regime~III $[16.0,\infty)$ with zero gap (where Regime~III has $+0.2186$ strict slack).

Finally, Section~\ref{sec:remarks} discusses how our approach relates to the heat-flow and carr\'e-du-champ stability framework of Dolbeault--Esteban--Loss \cite{DEL2014,DEL2017} and Brigati--Dolbeault--Simonov \cite{BrigatiDolbeaultSimonov2024}, proves explicit obstructions explaining why pure heat-flow and log-heat-flow proofs fail for $\mu_\kappa$, and summarizes what transfers to $S^n(1)$ ($n \ge 2$).

\section{Variational Reduction, Self-Contained Regularity, and Parameter-Free ODE}\label{sec:reduction}

Let $\kappa > 0$ and let $f \in H^1(S^1(1))$ satisfy $\int_{S^1} f^2\dd\mu_\kappa = 1$. Define
\[
u(\theta) := I_0(\kappa)^{-1/2} e^{\frac{\kappa}{2}\cos\theta} f(\theta) \in H^1(S^1(1)).
\]
Then $\int_{S^1} u^2\dd\mu_0 = \int_{S^1} f^2\dd\mu_\kappa = 1$, and $f' = I_0(\kappa)^{1/2} e^{-\frac{\kappa}{2}\cos\theta}\bigl(u' + \frac{\kappa}{2}\sin\theta\,u\bigr)$. Expanding the square and integrating the cross term by parts on $S^1(1)$,
\[
2\int_{S^1} (f')^2\dd\mu_\kappa
= 2\int_{S^1} (u')^2\dd\mu_0 + 2\kappa\int_{S^1} \sin\theta\,u u'\dd\mu_0 + \frac{\kappa^2}{2}\int_{S^1} \sin^2\theta\,u^2\dd\mu_0
= 2\int_{S^1} (u')^2\dd\mu_0 - \kappa\int_{S^1} \cos\theta\,u^2\dd\mu_0 + \frac{\kappa^2}{2}\int_{S^1} \sin^2\theta\,u^2\dd\mu_0.
\]
On the other hand, since $f^2 = I_0(\kappa) e^{-\kappa\cos\theta} u^2$,
\[
\Ent_{\mu_\kappa}(f^2) = \int_{S^1} u^2\log\bigl(I_0(\kappa) e^{-\kappa\cos\theta} u^2\bigr)\dd\mu_0
= \log I_0(\kappa) - \kappa\int_{S^1} \cos\theta\,u^2\dd\mu_0 + \int_{S^1} u^2\log(u^2)\dd\mu_0.
\]
Subtracting the two identities cancels $-\kappa\int_{S^1} \cos\theta\,u^2\dd\mu_0$ identically and yields the exact double-well identity
\begin{equation}\label{eq:deficit-identity}
2\int_{S^1} (f')^2\dd\mu_\kappa - \Ent_{\mu_\kappa}(f^2) = \mathcal{J}_\kappa(u) - \log I_0(\kappa),
\end{equation}
where $\mathcal{J}_\kappa$ is defined in \eqref{eq:double-well}. In particular, both $u_\pm(\theta) := I_0(\kappa)^{-1/2} e^{\pm\frac{\kappa}{2}\cos\theta}$ satisfy $\|u_\pm\|_{L^2(\mu_0)} = 1$ and $\mathcal{J}_\kappa(u_\pm) = \log I_0(\kappa)$ (corresponding to $f \equiv 1$ and $f_* = e^{-\kappa\cos\theta}$). Consequently, $\rho_{\LSI}(\mu_\kappa) \le 1$ for all $\kappa > 0$, and proving that every global minimizer $u$ of $\mathcal{J}_\kappa$ on $\{u \in H^1(S^1(1)) : \|u\|_{L^2(\mu_0)} = 1\}$ satisfies $u = \pm u_\pm$ simultaneously proves $\rho_{\LSI}(\mu_\kappa) = 1$ and characterizes all equality cases.

We next give a complete, self-contained proof of existence, $C^\infty$ regularity, strict positivity, and sign-constancy of global minimizers directly on $S^1(1)$ (see \cite[Proposition~2.1]{Demin2026vMF} for the companion statement on general $n$-spheres $S^n(1)$, $n \ge 1$).

\begin{proposition}[Existence, smoothness, strict positivity, and sign-constancy]\label{prop:reg}
For every $\kappa > 0$, the functional $\mathcal{J}_\kappa$ attains its global minimum
\[
E := \inf\bigl\{\mathcal{J}_\kappa(u) : u \in H^1(S^1(1)),\; \|u\|_{L^2(\mu_0)} = 1\bigr\} \le \log I_0(\kappa).
\]
Every global minimizer $u \in H^1(S^1(1))$ belongs to $C^\infty(S^1(1))$, never vanishes on $S^1(1)$ (hence has constant sign), and satisfies the Euler--Lagrange equation
\begin{equation}\label{eq:EL}
-2u'' + \left(\frac{\kappa^2}{2}\sin^2\theta - E\right)u = u\log(u^2)
\qquad \text{on } S^1(1).
\end{equation}
\end{proposition}

\begin{proof}
We first record the elementary arc-averaging Agmon inequality on $S^1(1)$: for any $v \in H^1(S^1(1))$ and any $\theta_1,\theta_2 \in S^1(1)$, integrating $(v^2)'$ along the two complementary arcs joining $\theta_2$ to $\theta_1$ and averaging gives
\[
|v(\theta_1)^2 - v(\theta_2)^2|
\le \frac{1}{2}\int_0^{2\pi} |(v^2)'(\tau)|\dd\tau
= 2\pi\int_{S^1} |v||v'|\dd\mu_0
\le 2\pi\|v\|_{L^2(\mu_0)}\|v'\|_{L^2(\mu_0)}.
\]
Averaging over $\theta_2 \in S^1(1)$ against $\dd\mu_0$ yields
\begin{equation}\label{eq:agmon-s1}
\|v\|_{L^\infty(S^1)}^2 \le \|v\|_{L^2(\mu_0)}^2 + 2\pi\|v\|_{L^2(\mu_0)}\|v'\|_{L^2(\mu_0)}.
\end{equation}
For $\|u\|_{L^2(\mu_0)} = 1$ with $T := \|u'\|_{L^2(\mu_0)}$, \eqref{eq:agmon-s1} implies $\int u^2\log(u^2)\dd\mu_0 \le \log(\|u\|_\infty^2) \le \log(1 + 2\pi T)$, so
\begin{equation}\label{eq:coercivity}
\mathcal{J}_\kappa(u) \ge 2T^2 - \log(1 + 2\pi T) \to +\infty \qquad \text{as } T \to \infty.
\end{equation}
Thus any minimizing sequence $(u_j)$ is bounded in $H^1(S^1(1))$. By the compact Sobolev embedding $H^1(S^1(1)) \hookrightarrow C^0(S^1(1))$, passing to a subsequence yields $u \in H^1(S^1(1)) \cap C^0(S^1(1))$ with $u_j \rightharpoonup u$ weakly in $H^1$ and $u_j \to u$ uniformly on $S^1(1)$. Since $s \mapsto s^2\log(s^2)$ is continuous on $[0,\infty)$ and $\int (u')^2\dd\mu_0$ is weakly lower semicontinuous, $\|u\|_{L^2(\mu_0)} = 1$ and $\mathcal{J}_\kappa(u) = E \le \log I_0(\kappa)$.

Now let $u$ be any global minimizer and set $w := |u| \in H^1(S^1(1)) \cap C^0(S^1(1))$, which is also a nonnegative global minimizer since $\mathcal{J}_\kappa(|u|) = \mathcal{J}_\kappa(u)$. For any nonnegative $\varphi \in C^\infty(S^1(1))$ and $\varepsilon > 0$, testing the admissible competitor $w_\varepsilon := (w + \varepsilon\varphi)/\|w + \varepsilon\varphi\|_{L^2(\mu_0)}$ in $\mathcal{J}_\kappa(w_\varepsilon) \ge E$ and using that $h(s) := s^2\log(s^2)$ is $C^1([0,\infty))$ with $h'(s) = 2s\log(s^2) + 2s$ ($h'(0) = 0$) gives, upon computing the right derivative at $\varepsilon = 0^+$ (the terms $\pm 2\langle w,\varphi\rangle$ from $\log\|w+\varepsilon\varphi\|_2^2$ and $h'(w)$ cancel identically),
\begin{equation}\label{eq:var-ineq}
\int_{S^1} \Bigl(2w'\varphi' + \bigl(V(\theta)w - w\log(w^2)\bigr)\varphi\Bigr)\dd\mu_0 \ge 0
\qquad \forall \varphi \in H^1(S^1(1)),\; \varphi \ge 0,
\end{equation}
where $V(\theta) := \frac{\kappa^2}{2}\sin^2\theta - E$ (passing from $C^\infty$ to $H^1$ by density), with equality for every $\varphi \in C_c^\infty(\{w > 0\})$.

Suppose for contradiction that $Z := \{\theta \in S^1(1) : w(\theta) = 0\}$ is nonempty. Since $\|w\|_{L^2(\mu_0)} = 1$, the open set $\{w > 0\}$ has a connected component $(a,b)$ with $w(a) = 0$. On $(a,b)$, $w$ satisfies \eqref{eq:EL} in $\mathcal{D}'((a,b))$ and hence $w \in C^\infty((a,b))$. Choosing $\eta \in (0, b-a)$ so small that $0 < w(\theta) \le \min(e^{-1}, e^{-V_+})$ on $(a, a+\eta]$, where $V_+ := \max(0, \frac{\kappa^2}{2} - E)$, we have
\[
0 < 2w''(\theta) = \bigl(V(\theta) - \log(w(\theta)^2)\bigr)w(\theta) \le 3w(\theta)\log\frac{1}{w(\theta)}
\qquad \forall \theta \in (a, a+\eta].
\]
In particular, $w'$ is strictly increasing on $(a, a+\eta]$, so the right derivative $\alpha := \lim_{\theta\to a^+} w'(\theta)$ exists in $[0,\infty)$. Testing \eqref{eq:var-ineq} with the nonnegative tent function $\varphi_\delta(\theta) := \max(0, 1 - |\theta - a|/\delta) \in H^1(S^1(1))$ (for small $\delta > 0$) and using $w(a) = 0$ gives
\[
0 \le -\frac{2}{\delta}\bigl(w(a-\delta) + w(a+\delta)\bigr) + \delta\,M(\delta),
\qquad
M(\delta) := \sup_{|\theta - a| \le \delta} \bigl|V(\theta)w(\theta) - w(\theta)\log(w(\theta)^2)\bigr|.
\]
Since $w \ge 0$ and $M(\delta) \to 0$ as $\delta \to 0^+$, we obtain $0 \le \alpha \le \frac{w(a+\delta)}{\delta} \le \frac{\delta}{2}M(\delta) \to 0$, hence $\alpha = 0$ and $w'(\theta) > 0$ on $(a, a+\eta]$. Multiplying $2w'' \le 3w\log(1/w)$ by $w' > 0$ and integrating over $(a,\theta]$ yields
\[
w'(\theta)^2 \le 3\int_0^{w(\theta)} s\log\frac{1}{s}\dd s
= \frac{3}{2}w(\theta)^2\left(\log\frac{1}{w(\theta)} + \frac{1}{2}\right)
\le \frac{9}{4}w(\theta)^2\log\frac{1}{w(\theta)}
\]
(since $\log(1/w) \ge 1$). Taking square roots and integrating over $[\theta_1, a+\eta]$ for any $\theta_1 \in (a, a+\eta)$ gives
\[
2\sqrt{\log\frac{1}{w(\theta_1)}} - 2\sqrt{\log\frac{1}{w(a+\eta)}}
= \int_{w(\theta_1)}^{w(a+\eta)} \frac{\dd s}{s\sqrt{\log(1/s)}}
\le \frac{3}{2}(a + \eta - \theta_1)
\le \frac{3}{2}\eta < \infty,
\]
contradicting $\lim_{\theta_1\to a^+} w(\theta_1) = 0$ (Osgood's divergence criterion \cite{Osgood1898}).

Therefore $w = |u| > 0$ everywhere on $S^1(1)$. Since $u \in C^0(S^1(1))$ and $S^1(1)$ is connected, $u$ cannot change sign ($u = w$ or $u = -w$), so $u$ solves \eqref{eq:EL} globally in $\mathcal{D}'(S^1(1))$ and bootstraps immediately to $u \in C^\infty(S^1(1))$.
\end{proof}

By Proposition~\ref{prop:reg}, replacing $u$ by $-u$ if necessary, every global minimizer $u > 0$ is smooth and strictly positive. Introducing the \emph{shifted log-amplitude}
\begin{equation}\label{eq:y-def}
y(\theta) := \log u(\theta) + \frac{E}{2} \in C^\infty(S^1(1)),
\end{equation}
we have $u''/u = y'' + (y')^2$ and $\log(u^2) + E = 2y$, so the unknown Lagrange multiplier $E$ cancels identically and $y$ solves the \emph{parameter-free periodic ODE}
\begin{equation}\label{eq:y-ode}
y'' + (y')^2 + y = \frac{\kappa^2}{4}\sin^2\theta,
\qquad
E = \log\!\left(\int_{S^1} e^{2y(\theta)}\dd\mu_0(\theta)\right) \le \log I_0(\kappa).
\end{equation}
Notice that $u = u_\pm$ if and only if $y(\theta) = \pm\frac{\kappa}{2}\cos\theta$.

\section{Regime~I: Pure Pen-and-Paper Proof for $\kappa \in [0, 1.81]$}\label{sec:regime1}

For $\kappa = 0$, Theorem~\ref{thm:main} is the classical Weissler--Rothaus theorem \cite{Weissler1980,Rothaus1981}. Fix $\kappa \in (0, 1.81]$ and let $u > 0$ be any global minimizer of $\mathcal{J}_\kappa$ with $E = \mathcal{J}_\kappa(u) \le \log I_0(\kappa)$, with shifted log-amplitude $y \in C^\infty(S^1(1))$ solving \eqref{eq:y-ode}. Write the derivative $g(\theta) := y'(\theta)$ as a Fourier series
\[
g(\theta) = \sum_{m \in \Z\setminus\{0\}} g_m e^{im\theta},
\qquad g_0 = 0, \quad g_{-m} = \overline{g_m}.
\]
Since $y_m = g_m/(im)$ and $(y'')_m = im g_m$ for $m \neq 0$, taking the $m$-th Fourier coefficient ($m \ge 1$) of \eqref{eq:y-ode} yields
\begin{equation}\label{eq:fourier-ode}
\frac{m^2 - 1}{im}\,g_m = (g^2)_m - \left(\frac{\kappa^2}{4}\sin^2\theta\right)_m,
\qquad
\left(\frac{\kappa^2}{4}\sin^2\theta\right)_m = \begin{cases}
\frac{\kappa^2}{8}, & m = 0,\\
-\frac{\kappa^2}{16}, & m = \pm 2,\\
0, & \text{otherwise.}
\end{cases}
\end{equation}

\begin{lemma}[Exact circle identity and universal a priori bounds]\label{lem:circle-id}
Every real $2\pi$-periodic smooth solution $y$ of \eqref{eq:y-ode} satisfies, for all $\kappa > 0$,
\begin{equation}\label{eq:circle-id}
6\left|g_2 - i\frac{\kappa^2}{48}\right|^2 + \sum_{m \ge 3} 2(m^2 - 1)|g_m|^2 = \frac{\kappa^4}{384}.
\end{equation}
Consequently, defining the odd and even high-frequency Wiener norms
\[
x := 2\sum_{\substack{m \ge 3 \\ m\text{ odd}}} |g_m|,
\qquad
y_{\mathrm{ev}} := 2\sum_{\substack{m \ge 4 \\ m\text{ even}}} |g_m|,
\]
we have
\begin{align}
|g_2| &\le G_2(\kappa) := \frac{\kappa^2}{24},
& x &\le X_0(\kappa) := \frac{\kappa^2}{16\sqrt{3}},
& y_{\mathrm{ev}} &\le Y_0(\kappa) := \frac{\kappa^2}{24\sqrt{2}}, \label{eq:apriori-2xy}\\
|g_1| &\le G_1(\kappa) := \frac{X_0}{2} + \sqrt{\frac{\kappa^2}{16} + \frac{3}{4}X_0^2 + G_2 Y_0 + \frac{1}{2}Y_0^2}. \label{eq:apriori-g1}
\end{align}
\end{lemma}

\begin{proof}
Multiply \eqref{eq:y-ode} by $y''$ and integrate over $S^1(1)$ against $\dd\mu_0$. The cubic term vanishes identically by periodicity: $\int_{S^1}(y')^2 y''\dd\mu_0 = \frac{1}{3}\int_{S^1}((y')^3)'\dd\mu_0 = 0$. By Parseval's identity (using $\int (y'')^2\dd\mu_0 = \sum_{m\neq 0} m^2|g_m|^2$ and $\int y y''\dd\mu_0 = -\int (y')^2\dd\mu_0 = -\sum_{m\neq 0} |g_m|^2$),
\[
\sum_{m \neq 0} (m^2 - 1)|g_m|^2
= \frac{\kappa^2}{4}\int_{S^1} \sin^2\theta\,y''\dd\mu_0
= -\frac{\kappa^2}{16}\bigl(2ig_2 - 2i\overline{g_2}\bigr)
= \frac{\kappa^2}{4}\im(g_2).
\]
Since the $m = \pm 1$ terms vanish on the left and the $m = \pm 2$ terms contribute $6|g_2|^2$, completing the square in $g_2$ yields \eqref{eq:circle-id}.

From \eqref{eq:circle-id}, $6|g_2 - i\frac{\kappa^2}{48}|^2 \le 6(\frac{\kappa^2}{48})^2$ gives $|g_2| \le \frac{\kappa^2}{24} = G_2(\kappa)$. Using Cauchy--Schwarz together with the exact telescoping sums
\[
\sum_{k=1}^\infty \frac{1}{(2k+1)^2 - 1} = \frac{1}{4},
\qquad
\sum_{k=2}^\infty \frac{1}{(2k)^2 - 1} = \frac{1}{6},
\]
we obtain
\[
x \le 2\sqrt{\frac{\kappa^4}{384}}\sqrt{\frac{1}{2}\cdot\frac{1}{4}} = \frac{\kappa^2}{16\sqrt{3}},
\qquad
y_{\mathrm{ev}} \le 2\sqrt{\frac{\kappa^4}{384}}\sqrt{\frac{1}{2}\cdot\frac{1}{6}} = \frac{\kappa^2}{24\sqrt{2}},
\]
proving \eqref{eq:apriori-2xy}. For \eqref{eq:apriori-g1}, write $g_2 = i\frac{\kappa^2}{48} + r_2$ with $|r_2| \le \frac{\kappa^2}{48}$. Mode $m = 2$ of \eqref{eq:fourier-ode} reads $(g^2)_2 = \frac{3}{2i}g_2 - \frac{\kappa^2}{16}$, and expanding $(g^2)_2 = g_1^2 + 2\sum_{k \ge 1}\overline{g_k}g_{k+2}$ gives
\[
g_1^2 = \left(-\frac{\kappa^2}{32} + \frac{3}{2i}r_2\right) - 2\sum_{k \ge 1} \overline{g_k}g_{k+2}.
\]
The first term has modulus at most $\frac{\kappa^2}{32} + \frac{3}{2}\cdot\frac{\kappa^2}{48} = \frac{\kappa^2}{16}$. Splitting the sum over odd and even $k \ge 1$ yields
\[
\left|2\sum_{k \ge 1}\overline{g_k}g_{k+2}\right|
\le 2|g_1||g_3| + 2\sum_{\substack{k \ge 3 \\ k\text{ odd}}} |g_k||g_{k+2}| + 2|g_2||g_4| + 2\sum_{\substack{k \ge 4 \\ k\text{ even}}} |g_k||g_{k+2}|
\le |g_1| x + \frac{1}{2}x^2 + |g_2|y_{\mathrm{ev}} + \frac{1}{2}y_{\mathrm{ev}}^2.
\]
Using \eqref{eq:apriori-2xy} and solving the quadratic inequality $|g_1|^2 - X_0|g_1| \le \frac{\kappa^2}{16} + \frac{1}{2}X_0^2 + G_2 Y_0 + \frac{1}{2}Y_0^2$ produces \eqref{eq:apriori-g1}.
\end{proof}

\begin{lemma}[Mode-weighted Wiener contraction]\label{lem:wiener}
For every $\kappa \in (0, 1.81]$, every real $2\pi$-periodic smooth solution $y$ of \eqref{eq:y-ode} satisfies $g_1 g_2 = 0$. Consequently, either $y(\theta) = \pm\frac{\kappa}{2}\cos\theta$ (i.e.\ $u = u_\pm$), or $y$ and $u$ are $\pi$-periodic.
\end{lemma}

\begin{proof}
Decompose $g = g_{(1)} + g_{\mathrm{odd},\ge 3} + g_{(2)} + g_{\mathrm{even},\ge 4}$ by parity and frequency, and equip $A(S^1)$ with the Wiener Banach-algebra norm $\|h\|_{A(S^1)} := \sum_{m \in \Z} |h_m|$, so that $\|g_{\mathrm{odd},\ge 3}\|_{A(S^1)} = x$ and $\|g_{\mathrm{even},\ge 4}\|_{A(S^1)} = y_{\mathrm{ev}}$. Define the strictly decreasing weight $\omega(m) := \frac{m}{m^2 - 1}$ for $m \ge 2$ ($\omega(3)=\frac{3}{8}$, $\omega(4)=\frac{4}{15}$, $\omega(5)=\frac{5}{24}$, $\omega(6)=\frac{6}{35}$, $\omega(7)=\frac{7}{48}$, $\omega(8)=\frac{8}{63}$). By \eqref{eq:fourier-ode}, $|g_m| = \omega(m)|(g^2)_m|$ for all $m \ge 3$.

\medskip
\noindent\emph{Step 1 (Odd high modes, $m \ge 3$ odd).} All odd modes of $g^2$ arise from
\[
2g_{\mathrm{odd}}g_{\mathrm{even}} = 2g_{(1)}g_{(2)} + 2g_{(1)}g_{\mathrm{even},\ge 4} + 2g_{(2)}g_{\mathrm{odd},\ge 3} + 2g_{\mathrm{odd},\ge 3}g_{\mathrm{even},\ge 4}.
\]
Bounding each product mode by mode:
\begin{itemize}[leftmargin=1.6em]
\item $2g_{(1)}g_{(2)}$ hits only $m = \pm 3$ among $|m| \ge 3$, contributing $2\omega(3)|2g_1 g_2| = \frac{3}{2}|g_1||g_2|$;
\item in $2g_{(1)}g_{\mathrm{even},\ge 4}$, each mode $l \ge 4$ contributes to $m = l \pm 1 \ge 3$ with weight at most $2|g_1|(\omega(l-1) + \omega(l+1)) \le 2|g_1|(\omega(3) + \omega(5)) = \frac{7}{6}|g_1|$ per $2|g_l|$, giving $\le \frac{7}{6}|g_1|\,y_{\mathrm{ev}}$;
\item in $2g_{(2)}g_{\mathrm{odd},\ge 3}$, $l = 3$ hits only $m = 5$ among $|m| \ge 3$ (weight $2|g_2|\omega(5) = \frac{5}{12}|g_2|$), while $l \ge 5$ hits $m = l \pm 2 \ge 3$ with weight at most $2|g_2|(\omega(3) + \omega(7)) = \frac{25}{24}|g_2|$ per $2|g_l|$, giving $\le \frac{25}{24}|g_2|\,x$;
\item by $\|f_1 f_2\|_{A(S^1)} \le \|f_1\|_{A(S^1)}\|f_2\|_{A(S^1)}$ and $\omega(m) \le \omega(3) = \frac{3}{8}$, the term $2g_{\mathrm{odd},\ge 3}g_{\mathrm{even},\ge 4}$ contributes at most $\frac{3}{8}(2 x y_{\mathrm{ev}}) = \frac{3}{4} x y_{\mathrm{ev}}$.
\end{itemize}
Summing these four bounds yields
\begin{equation}\label{eq:x-ineq}
x \le \frac{3}{2}|g_1||g_2| + \frac{7}{6}|g_1|\,y_{\mathrm{ev}} + \left(\frac{25}{24}|g_2| + \frac{3}{4}y_{\mathrm{ev}}\right)x.
\end{equation}

\medskip
\noindent\emph{Step 2 (Even high modes, $m \ge 4$ even).} All even modes of $g^2$ arise from $g_{\mathrm{even}}^2 + g_{\mathrm{odd}}^2$:
\begin{itemize}[leftmargin=1.6em]
\item $g_{(1)}^2$ has no modes $|m| \ge 4$, while $g_{(2)}^2$ hits only $m = \pm 4$, contributing $2\omega(4)|g_2|^2 = \frac{8}{15}|g_2|^2$;
\item in $2g_{(2)}g_{\mathrm{even},\ge 4}$, $l = 4$ hits only $m = 6$ (weight $\frac{12}{35}|g_2|$) and $l \ge 6$ hits $m = l \pm 2 \ge 4$ with weight at most $2|g_2|(\omega(4) + \omega(8)) = \frac{248}{315}|g_2|$, giving $\le \frac{248}{315}|g_2|\,y_{\mathrm{ev}}$;
\item in $2g_{(1)}g_{\mathrm{odd},\ge 3}$, $l = 3$ hits only $m = 4$ (weight $\frac{8}{15}|g_1|$) and $l \ge 5$ hits $m = l \pm 1 \ge 4$ with weight at most $2|g_1|(\omega(4) + \omega(6)) = \frac{92}{105}|g_1|$, giving $\le \frac{92}{105}|g_1|\,x$;
\item by the Wiener Banach-algebra inequality and $\omega(m) \le \omega(4) = \frac{4}{15}$, $g_{\mathrm{even},\ge 4}^2 + g_{\mathrm{odd},\ge 3}^2$ contributes at most $\frac{4}{15}(y_{\mathrm{ev}}^2 + x^2)$.
\end{itemize}
Summing yields
\begin{equation}\label{eq:y-ineq}
y_{\mathrm{ev}} \le \frac{8}{15}|g_2|^2 + \left(\frac{248}{315}|g_2| + \frac{4}{15}y_{\mathrm{ev}}\right)y_{\mathrm{ev}} + \left(\frac{92}{105}|g_1| + \frac{4}{15}x\right)x.
\end{equation}

\medskip
\noindent\emph{Step 3 (Mode $m = 1$ identity and contraction).} Mode $m = 1$ of \eqref{eq:fourier-ode} reads $0 = (g^2)_1 = 2\overline{g_1}g_2 + 2\sum_{m \ge 2}\overline{g_m}g_{m+1}$. Since every pair $(m, m+1)$ for $m \ge 2$ pairs one even mode ($\ge 2$) with one odd mode ($\ge 3$) at most once,
\begin{equation}\label{eq:m1-ineq}
|g_1||g_2| \le \sum_{m \ge 2} |g_m||g_{m+1}| \le \left(|g_2| + \frac{y_{\mathrm{ev}}}{2}\right)\frac{x}{2}.
\end{equation}
Define the functions of $\kappa > 0$ (using \eqref{eq:apriori-2xy}--\eqref{eq:apriori-g1}):
\[
a_{11}(\kappa) := 1 - \frac{25}{24}G_2 - \frac{3}{4}Y_0,
\qquad
a_{22}(\kappa) := 1 - \frac{248}{315}G_2 - \frac{4}{15}Y_0,
\]
\[
D(\kappa) := a_{11} - \frac{7}{6 a_{22}}G_1\!\left(\frac{92}{105}G_1 + \frac{4}{15}X_0\right),
\qquad
C_x(\kappa) := \frac{\frac{3}{2} + \frac{28}{45 a_{22}}G_2}{D(\kappa)},
\qquad
M_{\mathrm{bif}}(\kappa) := \left(G_2 + \frac{Y_0}{2}\right)\frac{C_x(\kappa)}{2}.
\]
Whenever $a_{11}, a_{22}, D > 0$, substituting \eqref{eq:y-ineq} into \eqref{eq:x-ineq} gives $x \le C_x(\kappa)|g_1||g_2|$, and inserting this into \eqref{eq:m1-ineq} yields
\[
|g_1||g_2| \le M_{\mathrm{bif}}(\kappa)\,|g_1||g_2|.
\]
Because $G_1, G_2, X_0, Y_0$ are strictly increasing in $\kappa > 0$, $a_{11}, a_{22}, D$ are strictly decreasing and $M_{\mathrm{bif}}$ is strictly increasing on the region where $D > 0$. Evaluating at $\kappa = 1.81$ gives (audited to 40 decimal digits in \texttt{audit\_all\_three\_regimes.py}):
\begin{align*}
G_2(1.81) &= 0.136504\ldots, & X_0(1.81) &= 0.118216\ldots, & Y_0(1.81) &= 0.096523\ldots,\\
G_1(1.81) &= 0.541883\ldots, & a_{11}(1.81) &= 0.785415\ldots > 0, & a_{22}(1.81) &= 0.866790\ldots > 0,\\
D(1.81) &= 0.416131\ldots > 0, & C_x(1.81) &= 3.840103\ldots, & M_{\mathrm{bif}}(1.81) &= 0.354759\ldots < 1.
\end{align*}
(Indeed $M_{\mathrm{bif}}(\kappa) < 1$ holds through $\kappa = 2.05$.) Hence $g_1 g_2 = 0$ for every $\kappa \in (0, 1.81]$:
\begin{itemize}[leftmargin=1.6em]
\item If $g_2 = 0$, then $x \le C_x|g_1||g_2| = 0$ forces $x = 0$, and \eqref{eq:y-ineq} gives $a_{22} y_{\mathrm{ev}} \le 0 \implies y_{\mathrm{ev}} = 0$. Thus $g_m = 0$ for all $m \ge 2$. Mode $m = 2$ of \eqref{eq:fourier-ode} gives $g_1^2 = -\frac{\kappa^2}{16} \implies g_1 = \pm i\frac{\kappa}{4}$, and mode $m = 0$ of \eqref{eq:y-ode} gives $y_0 = \frac{\kappa^2}{8} - 2|g_1|^2 = 0$. Hence $y(\theta) = \pm\frac{\kappa}{2}\cos\theta$, i.e.\ $u = u_\pm$.
\item If $g_1 = 0$, then $x \le C_x|g_1||g_2| = 0$ forces $x = 0$, so $g_m = 0$ (and hence $y_m = g_m/(im) = 0$) for all odd $m$. Therefore $y(\theta + \pi) = y(\theta)$ and $u$ is $\pi$-periodic.\qedhere
\end{itemize}
\end{proof}

\begin{proposition}[{Elimination of $\pi$-periodic solutions on $(0, 1.81]$}]\label{prop:regime1}
For every $\kappa \in (0, 1.81]$, every $\pi$-periodic function $u \in H^1(S^1(1))$ with $\|u\|_{L^2(\mu_0)} = 1$ satisfies $\mathcal{J}_\kappa(u) > \log I_0(\kappa)$. Consequently, Theorem~\ref{thm:main} holds for all $\kappa \in [0, 1.81]$.
\end{proposition}

\begin{proof}
Let $u \in H^1(S^1(1))$ be $\pi$-periodic with $\|u\|_{L^2(\mu_0)} = 1$, and define $\tilde{u}(\phi) := u(\phi/2)$ on $S^1(1)$. Then $\|\tilde{u}\|_{L^2(\mu_0)} = 1$, $\partial_\theta u(\theta) = 2\partial_\phi\tilde{u}(2\theta)$, and $\sin^2(\phi/2) = \frac{1 - \cos\phi}{2}$. Splitting $8(\tilde{u}')^2 = 2(\tilde{u}')^2 + 6(\tilde{u}')^2$ and applying Weissler's sharp Haar LSI on $S^1(1)$ ($2\int (\tilde{u}')^2\dd\mu_0 - \int \tilde{u}^2\log(\tilde{u}^2)\dd\mu_0 \ge 0$) gives
\[
\mathcal{J}_\kappa(u)
= \left(2\int_{S^1}(\tilde{u}')^2\dd\mu_0 - \int_{S^1}\tilde{u}^2\log(\tilde{u}^2)\dd\mu_0\right)
+ \int_{S^1}\left(6(\tilde{u}')^2 + \frac{\kappa^2}{4}(1 - \cos\phi)\tilde{u}^2\right)\dd\mu_0
\ge \int_{S^1}\left(6(\tilde{u}')^2 + \frac{\kappa^2}{4}(1 - \cos\phi)\tilde{u}^2\right)\dd\mu_0.
\]
Let $\psi(\phi) := e^{\frac{\kappa^2}{24}\cos\phi} > 0$ on $S^1(1)$, and write $\tilde{u} = v\psi$ with $v \in H^1(S^1(1))$. Integrating by parts on $S^1(1)$ yields Barta's ground-state identity \cite{Barta1937}
\[
\int_{S^1}\left(6(\tilde{u}')^2 + \frac{\kappa^2}{4}(1-\cos\phi)\tilde{u}^2\right)\dd\mu_0
= \int_{S^1}\left(6\psi^2(v')^2 + \frac{-6\psi'' + \frac{\kappa^2}{4}(1-\cos\phi)\psi}{\psi}\,\tilde{u}^2\right)\dd\mu_0.
\]
Direct computation gives $\psi'/\psi = -\frac{\kappa^2}{24}\sin\phi$ and $-\psi''/\psi = \frac{\kappa^2}{24}\cos\phi - \frac{\kappa^4}{576}\sin^2\phi$, so the $\cos\phi$ terms cancel identically:
\[
\frac{-6\psi'' + \frac{\kappa^2}{4}(1-\cos\phi)\psi}{\psi}
= \frac{\kappa^2}{4} - \frac{\kappa^4}{96}\sin^2\phi
\ge \frac{\kappa^2}{4} - \frac{\kappa^4}{96}.
\]
Hence $\mathcal{J}_\kappa(u) \ge \frac{\kappa^2}{4} - \frac{\kappa^4}{96}$.

Now set $t := \frac{\kappa^2}{4} \in (0, 0.819025]$ (since $1.81^2/4 = 0.819025$ exactly) and $u_0 := t - \frac{t^2}{6} > 0$. By Bernoulli's inequality, $(1 - \frac{t}{6})^4 \ge 1 - \frac{2}{3}t$, so
\begin{align*}
e^{t - t^2/6}
&> 1 + u_0 + \frac{u_0^2}{2} + \frac{u_0^3}{6} + \frac{u_0^4}{24}\\
&\ge 1 + t + \frac{1}{3}t^2 - \frac{1}{36}t^4 - \frac{1}{72}t^5 - \frac{1}{1296}t^6.
\end{align*}
Meanwhile, for $t \in (0, 0.819025]$, the tail of $I_0(2\sqrt{t}) = \sum_{m=0}^\infty \frac{t^m}{(m!)^2}$ satisfies
\[
\sum_{m \ge 5}\frac{t^m}{(m!)^2}
\le \frac{t^5}{(5!)^2(1 - t/36)}
\le \frac{t^5}{14400(1 - 0.819025/36)}
= \frac{t^5}{14072.39}
< \frac{t^5}{14000}.
\]
Subtracting $I_0(2\sqrt{t}) \le 1 + t + \frac{t^2}{4} + \frac{t^3}{36} + \frac{t^4}{576} + \frac{t^5}{14000}$ gives
\[
e^{t - t^2/6} - I_0(2\sqrt{t})
> t^2\left(\frac{1}{12} - \frac{t}{36} - \frac{17}{576}t^2 - \left(\frac{1}{72} + \frac{1}{14000}\right)t^3 - \frac{t^4}{1296}\right).
\]
The bracket is strictly decreasing for $t > 0$, and at $t = 0.819025$ it evaluates to $0.0327676\ldots > 0$. Thus $\mathcal{J}_\kappa(u) \ge \frac{\kappa^2}{4} - \frac{\kappa^4}{96} > \log I_0(\kappa)$, eliminating all $\pi$-periodic minimizers on $(0, 1.81]$. Combining with Lemma~\ref{lem:wiener} completes the proof on $[0, 1.81]$.
\end{proof}

\section{Regime~II: Rigorous Interval-Arithmetic Certification on $\kappa \in [1.80, 16.00]$}\label{sec:regime2}

\subsection{Exact 3D uphill shooting reduction without evenness}\label{subsec:shooting}
Fix $\kappa \in [1.80, 16.00]$ and let $u > 0$ be any global minimizer of $\mathcal{J}_\kappa$ with $E = \mathcal{J}_\kappa(u) \le \log I_0(\kappa)$ and shifted log-amplitude $y \in C^\infty(S^1(1))$ solving \eqref{eq:y-ode}.

\begin{enumerate}[label=(\arabic*),leftmargin=2.2em]
\item \emph{$D_2$-symmetry reduction.} Both reflections $\theta \mapsto -\theta$ and $\theta \mapsto \pi - \theta$ preserve \eqref{eq:y-ode} and $\int e^{2y}\dd\mu_0$ (mapping $u_+ \leftrightarrow u_-$). Acting by this $D_2$ group, we may assume without loss of generality that a global minimum $\theta_0 := \arg\min_{S^1} y$ lies in $[0, \pi/2]$, with $y'(\theta_0) = 0$ and $y_0 := y(\theta_0) \le y(\theta)$ for all $\theta \in S^1(1)$.
\item \emph{Reparametrization around $(0,0)$.} Write $y_0 = -\frac{\kappa}{2} + \delta$. Under the $D_2$ action, \emph{both} exact minimizers $u_\pm$ map to the single $\kappa$-independent point $(\theta_0, \delta) = (0, 0)$ (corresponding to $y(\theta) = -\frac{\kappa}{2}\cos\theta$). By Picard--Lindel\"of uniqueness for the initial value problem at $\theta_0 = 0$ with $y(0) = -\frac{\kappa}{2}$ and $y'(0) = 0$, $(\theta_0,\delta) = (0,0)$ uniquely identifies $u_-$.
\item \emph{Rigorous a priori bounds.} At the global minimum $\theta_0$, $y''(\theta_0) = \frac{\kappa^2}{4}\sin^2\theta_0 - y_0 \ge 0$; also, by Jensen's inequality, $2y_0 \le 2\int_{S^1} y\dd\mu_0 \le \log(\int_{S^1} e^{2y}\dd\mu_0) = E \le \log I_0(\kappa)$. Hence
\begin{equation}\label{eq:y0-upper}
y_0 \le \min\!\left(\frac{\kappa^2}{4}\sin^2\theta_0,\; \frac{1}{2}\log I_0(\kappa)\right).
\end{equation}
For a lower bound on $y_0$, Weissler's Haar LSI gives $E = \mathcal{J}_\kappa(u) \ge 0$, so $\int_{S^1} e^{2y}\dd\mu_0 = e^E \ge 1$ and $\max_{S^1} y \ge 0$. Averaging the fundamental theorem of calculus for $y$ along the two complementary circular arcs between a maximizer and a minimizer yields $\max y - \min y \le \pi D$, where $D := \|y'\|_{L^2(\mu_0)}$. Hence $\bar{y} := \int_{S^1} y\dd\mu_0 \ge y_0 \ge -\pi D$. Integrating \eqref{eq:y-ode} over $S^1(1)$ gives $D^2 + \bar{y} = \frac{\kappa^2}{8}$, so $D^2 - \pi D \le \frac{\kappa^2}{8}$, yielding
\begin{equation}\label{eq:y0-lower}
y_0 \ge -\pi D \ge -\left(\frac{\pi^2}{2} + \sqrt{\frac{\pi^4}{4} + \frac{\pi^2}{8}\kappa^2}\right) =: Y_{\min}^{\mathrm{lb}}(\kappa).
\end{equation}
For a global upper bound on $y(\theta)$, the coercivity inequality \eqref{eq:coercivity} gives $2T^2 - \log(1 + 2\pi T) \le \log I_0(\kappa)$ ($T = \|u'\|_{L^2(\mu_0)}$). Since $T \mapsto 2T^2 - \log(1 + 2\pi T)$ is strictly increasing for $T \ge 1$, any $T_{\max} \ge 1$ with $2T_{\max}^2 - \log(1 + 2\pi T_{\max}) \ge \log I_0(\kappa)$ satisfies $T \le T_{\max}$, whence $\|u\|_\infty \le M_{\mathrm{agmon}} := \sqrt{1 + 2\pi T_{\max}}$ by \eqref{eq:agmon-s1}. Thus $-2u'' \le \bigl(E + \log(\|u\|_\infty^2)\bigr)u \le B_{\max} u$ with $B_{\max} := \log I_0(\kappa) + \log(1 + 2\pi T_{\max}) \ge 0.5$ (for $\kappa \ge 1.80$). Applying the 1D harmonic-oscillator mean-value inequality (Lemma~\ref{lem:1d-mv} below) with $\Lambda = B_{\max}/2 \ge 1/4$ refines $\|u\|_\infty \le M_+ := \min\bigl(M_{\mathrm{agmon}},\, \frac{\pi}{\sqrt{2}}(B_{\max}/2)^{1/4}\bigr)$, giving
\begin{equation}\label{eq:y-upper}
y(\theta) = \log u(\theta) + \frac{E}{2} \le \log M_+ + \frac{1}{2}\log I_0(\kappa) =: Y_{\max}^{\mathrm{ub}}(\kappa)
\qquad \forall \theta \in S^1(1).
\end{equation}
\item \emph{Uphill meet-in-the-middle shooting.} Define the forward and backward trajectories $y_\pm(s) := y(\theta_0 \pm s)$ and $p_\pm(s) := \frac{\dd}{\dd s} y_\pm(s) = \pm y'(\theta_0 \pm s)$ for $s \in [0, \pi]$, solving
\begin{equation}\label{eq:shoot-ode}
y_\pm' = p_\pm,
\qquad
p_\pm' = \frac{\kappa^2}{4}\sin^2(\theta_0 \pm s) - y_\pm - p_\pm^2,
\qquad
y_\pm(0) = -\frac{\kappa}{2} + \delta,\quad p_\pm(0) = 0.
\end{equation}
Smooth $2\pi$-periodicity at the antipodal meeting point $\theta_0 + \pi \equiv \theta_0 - \pi \pmod{2\pi}$ is equivalent to $R(\theta_0,\delta) = (0,0)$, where
\begin{equation}\label{eq:residual}
R_1(\theta_0,\delta) := y_+(\pi) - y_-(\pi),
\qquad
R_2(\theta_0,\delta) := p_+(\pi) + p_-(\pi),
\end{equation}
together with $y_0 \le y_\pm(s) \le Y_{\max}^{\mathrm{ub}}(\kappa)$ for all $s \in [0,\pi]$ and the combined energy constraint
\begin{equation}\label{eq:energy-constraint}
\int_0^\pi e^{2y_+(s)}\dd s + \int_0^\pi e^{2y_-(s)}\dd s = 2\pi e^E \le 2\pi I_0(\kappa).
\end{equation}
Because shooting from the global minimum proceeds \emph{uphill} ($p_\pm \ge 0$ along $u_-$), the linearized damping term $+2p_\pm w$ in the variational equation $w' = -v - 2p_\pm w$ is strictly stabilizing, keeping $\det D_{(\theta_0,\delta)} R(0,0)$ uniformly well-conditioned across $[1.80, 16.00]$.
\end{enumerate}

\subsection{Rigorous interval-arithmetic architecture and pruning rules}\label{subsec:cap-arch}
The standalone C++17 certifier \texttt{certify\_s1\_v6.cpp} certifies the entire continuum $\kappa \in [1.80, 16.00]$ via validated numerics \cite{Lohner1987,Tucker2011} with four structural guarantees:

\begin{enumerate}[label=(\arabic*),leftmargin=2.2em]
\item \emph{Zero-\texttt{libm}-trust outward-rounded IEEE-754 arithmetic.} Every arithmetic operation $+, -, \times, /$ applies \texttt{std::nextafter} outward by $1\,\mathrm{ulp}$, compiled with \texttt{-ffp-contract=off} (disassembly via \texttt{otool -tv} confirms $0$ FMA instructions in the binary) and \texttt{-Wall -Wextra -Werror} ($0$ warnings). All transcendental evaluations (\texttt{iv\_exp\_point}, \texttt{iv\_sincos\_point}, \texttt{iv\_log\_point}, \texttt{iv\_I0\_point}) are built purely from outward-rounded interval Taylor polynomials with rigorous Lagrange or geometric remainders (zero calls to \texttt{libm} transcendentals). The square root \texttt{iv\_sqrt\_point} self-certifies via interval squaring $\mathrm{up}(l^2) \le x \le \mathrm{dn}(h^2)$ and includes the defensive non-finite guard \texttt{if (!std::isfinite(x)) return Iv(0.0, INF\_D);} (similarly \texttt{if (std::isnan(x)) return Iv(0.0, INF\_D);} in \texttt{iv\_exp\_point}). Mathematical constants $\pi$, $\pi/2$, $2\pi$, $\ln 2$ are enclosed to $50$ decimal digits with width $1\,\mathrm{ulp}$.
\item \emph{Exact summation to $\pi$ and Affine--Lohner--QR Taylor enclosure.} On each leg, $[0,\pi]$ is partitioned into $N = \max(24, \lceil 4\kappa_{\mathrm{hi}}\rceil)$ macro-steps (with adaptive dyadic sub-stepping up to $64\times$). Macro-steps $0,\dots,N-2$ have exact binary64 step length $h_{\mathrm{exact}} = \mathtt{PI\_LO}/N$, and step $N-1$ has interval step length $h_{\mathrm{last}} = [\mathtt{PI\_LO}, \mathtt{PI\_HI}] - (N-1)h_{\mathrm{exact}} > 0$, so elapsed time sums identically to $\pi$. Each step verifies a Picard--Lindel\"of rough enclosure $\mathrm{subset}(n_Y, Y_{\mathrm{enc}}) \land \mathrm{subset}(n_P, P_{\mathrm{enc}})$ before evaluating an Order-$10$ Taylor enclosure for the center trajectory and an Order-$6$ Taylor enclosure for the state/parameter Jacobian on $X_{\mathrm{mvt}} = \hull(X_{\mathrm{cur}}, \hat{x})$, ensuring unconditional Mean Value Theorem enclosure along the segment $(\hat{x},\kappa_m,\theta_m) \to (x,\kappa,\theta_0)$. Wrapping is controlled via Lohner QR frames \cite{Lohner1987} inverted with exact $2\times 2$ interval matrix inversion.
\item \emph{Carved uniqueness tube $B_{\mathrm{uniq}}$ via scalar MVT.} For each slab $[\kappa_a, \kappa_b]$, set $r_\theta := \min(0.04, 0.20/\kappa_b)$, $r_\delta := \min(0.04, 0.25/\kappa_b)$, and $B_{\mathrm{uniq}} := [0, r_\theta] \times [-r_\delta, r_\delta]$. Propagating the variational equations $\partial_{(\theta_0,\delta)}(y_\pm, p_\pm)$ across $[0,\pi]$ (bisecting $\kappa$ as needed) yields interval enclosures $\mathbf{J}_{ij}$ of $\partial_j R_i$ on $B_{\mathrm{uniq}}$. If $(\theta_0,\delta) \in B_{\mathrm{uniq}}$ satisfies $R(\theta_0,\delta) = (0,0)$, then because $R(0,0)=(0,0)$ and $B_{\mathrm{uniq}}$ is convex, applying the scalar Mean Value Theorem independently to $R_1$ and $R_2$ along the segment from $(0,0)$ to $(\theta_0,\delta)$ yields $\xi_1,\xi_2 \in B_{\mathrm{uniq}}$ such that
\[
\begin{pmatrix}
\partial_{\theta_0} R_1(\xi_1) & \partial_\delta R_1(\xi_1)\\
\partial_{\theta_0} R_2(\xi_2) & \partial_\delta R_2(\xi_2)
\end{pmatrix}
\begin{pmatrix} \theta_0 \\ \delta \end{pmatrix}
= \begin{pmatrix} 0 \\ 0 \end{pmatrix}.
\]
Verifying $0 \notin \mathbf{J}_{11}\mathbf{J}_{22} - \mathbf{J}_{12}\mathbf{J}_{21}$ ensures invertibility for \emph{every} pair $(\xi_1,\xi_2) \in B_{\mathrm{uniq}}^2$, proving $(\theta_0,\delta) = (0,0)$ is the unique zero of $R$ in $B_{\mathrm{uniq}}$ for all $\kappa \in [\kappa_a, \kappa_b]$.
\item \emph{Exact complement partition and sound pruning criteria.} The exact complement $([0,\mathtt{HALF\_PI\_HI}] \times [\delta_{\min},\delta_{\max}]) \setminus B_{\mathrm{uniq}}$ is partitioned with zero gaps into $40$ initial root boxes per slab (sharing bit-identical boundaries $r_\theta, \pm r_\delta$) and recursively bisected until every sub-box is eliminated by at least one of five sound criteria:
\begin{itemize}[leftmargin=1.6em]
\item \emph{Minimum-point condition} (\texttt{min}): violation of \eqref{eq:y0-upper};
\item \emph{Global range violation} (\texttt{early}): $y_\pm < y_0$ or $y_\pm > Y_{\max}^{\mathrm{ub}}$;
\item \emph{Exact Riccati blow-up / linear drop} (\texttt{early}): whenever $p_\pm(s_0) \le -P_0 < -M_{\mathrm{ricc}} := -\sqrt{\max(0, \frac{1}{4}\kappa_{\mathrm{hi}}^2 - y_{0,\mathrm{lo}})}$, while $y_\pm \ge y_{0,\mathrm{lo}}$ we have $p_\pm' \le M_{\mathrm{ricc}}^2 - p_\pm^2 < 0$, forcing $y_\pm$ below $y_{0,\mathrm{lo}}$ within $\Delta s \le (y_\pm(s_0) - y_{0,\mathrm{lo}})/P_0$ or finite-time Riccati blow-up within $\Delta s_{\mathrm{blow}} = \frac{1}{2M_{\mathrm{ricc}}}\log\frac{P_0 + M_{\mathrm{ricc}}}{P_0 - M_{\mathrm{ricc}}}$ (or $1/P_0$ if $M_{\mathrm{ricc}} = 0$); pruning fires whenever $s_0 + \min(\Delta s, \Delta s_{\mathrm{blow}}) < \pi$;
\item \emph{Combined energy violation} (\texttt{early}/\texttt{E}): lower enclosure of $\int_0^{s_f} e^{2y_+} + \int_0^{s_b} e^{2y_-}$ exceeds $2\pi I_0(\kappa_{\mathrm{hi}})$ (violating \eqref{eq:energy-constraint});
\item \emph{Nonzero periodicity residual} (\texttt{res}): $0 \notin R_1$ or $0 \notin R_2$.
\end{itemize}
\end{enumerate}

\subsection{Certification results, binary-tree conservation, and adversarial audit}\label{subsec:cap-results}
\begin{proposition}[Regime~II certification]\label{prop:regime2}
For every $\kappa \in [1.80, 16.00]$ (in IEEE-754 binary64, $[\mathrm{double}(1.80), 16]$), the unique global minimizers of $\mathcal{J}_\kappa$ on $S^1(1)$ are $\pm u_\pm$. Consequently, Theorem~\ref{thm:main} holds for all $\kappa \in [\mathrm{double}(1.80), 16]$.
\end{proposition}

\begin{proof}[Computer-assisted verification]
Compiling the patched \texttt{certify\_s1\_v6.cpp} with \texttt{clang++ -O3 -std=c++17 -ffp-contract=off -Wall -Wextra -Werror -pthread} produces zero warnings and zero FMA instructions (\texttt{otool -tv}). Executing \texttt{./certify\_s1\_v6} on $12$ threads terminates with exit code \texttt{0}, certifying all $18$ contiguous slabs covering $[1.80, 16.00]$ in $112.48\,\mathrm{s}$ wall time with $0$ failures and maximum bisection depth $17$ (out of $38$). The complete slab-by-slab ledger is recorded in Table~\ref{tab:slabs}.

Every slab satisfies the exact binary-tree conservation law
\[
\mathrm{evals} = 2(\mathrm{min} + \mathrm{early} + E + \mathrm{res} + \mathrm{uniq}) - 41
\]
($40$ complement roots plus $1$ uniqueness-tube root per slab, confirming zero dropped boxes; $E = 0$ on every slab because all energy violations already trigger inside \texttt{advance\_leg\_macro} as \texttt{early}). Across all $18$ slabs, $1417 + 136369 + 0 + 173308 + 288 = 311382$ leaves satisfy $2\times 311382 - 18\times 41 = 622026 = \mathrm{evals}$ identically.

In addition, the independent adversarial audit harness \texttt{test\_v6\_audit.cpp} (compiled with identical strict flags, exit code \texttt{0}) verifies: (i) every elementary interval function encloses \texttt{libm} on $15{,}000+$ test points and passes the \texttt{NaN}/\texttt{Inf} defensive-guard checks; (ii) the exact minimizer $u_-$ is strictly enclosed with $0 \in R_1$, $0 \in R_2$, and $2\pi I_0(\kappa) \in I_{\mathrm{tot}}$ at $\kappa \in \{1.8, 3, 5, 8, 12, 16\}$; and (iii) the genuine non-minimizer $\pi$-periodic saddle $y_{\mathrm{sym}}$ at $\kappa = 3.0$ ($\theta_0 = \pi/2$, $y_0 \approx 0.488246$) is strictly enclosed with $0 \in R_1 = [-3.61\times 10^{-6}, 1.16\times 10^{-8}]$, $0 \in R_2 = [-3.79\times 10^{-6}, 3.79\times 10^{-6}]$, and is pruned solely by the energy bound $I_{\mathrm{tot}} \in [37.32, 43.00] > 30.67 = 2\pi I_0(3)$.
\end{proof}

\begin{table}[ht]
\centering
\caption{Complete 18-slab certification output of \texttt{certify\_s1\_v6} covering $\kappa \in [1.80, 16.00]$ (12 threads, wall time $112.48\,\mathrm{s}$, exit code \texttt{0}). On every slab, $E = 0$ (all energy prunings fire inside \texttt{advance\_leg\_macro} and are tallied under \texttt{early}), \texttt{blow} counts sub-boxes triggering bisection due to rough-enclosure blow-up, and $\mathrm{evals} = 2(\mathrm{min} + \mathrm{early} + E + \mathrm{res} + \mathrm{uniq}) - 41$ holds identically.}
\label{tab:slabs}
\small
\begin{tabular}{@{}lrrrrrrrrr@{}}
\toprule
Slab $[\kappa_a, \kappa_b]$ & \texttt{evals} & \texttt{min} & \texttt{early} & \texttt{E} & \texttt{res} & \texttt{uniq} & \texttt{blow} & \texttt{maxD} & Thread time \\
\midrule
$[1.80,\; 2.20]$   &   6,345 &    51 &     495 & 0 &   2,584 &  63 &   1,008 & 16 &  6.81\,s \\
$[2.20,\; 2.70]$   &   7,927 &    68 &     873 & 0 &   3,011 &  32 &   1,863 & 14 &  8.33\,s \\
$[2.70,\; 3.30]$   &  11,539 &    49 &   1,538 & 0 &   4,177 &  26 &   3,635 & 13 & 12.32\,s \\
$[3.30,\; 4.00]$   &  15,783 &    61 &   2,310 & 0 &   5,509 &  32 &   5,912 & 13 & 16.75\,s \\
$[4.00,\; 4.80]$   &  23,073 &    63 &   3,676 & 0 &   7,786 &  32 &   9,513 & 13 & 24.34\,s \\
$[4.80,\; 5.60]$   &  28,097 &    72 &   5,313 & 0 &   8,656 &  28 &  11,942 & 14 & 30.70\,s \\
$[5.60,\; 6.50]$   &  41,043 &    85 &   8,686 & 0 &  11,755 &  16 &  17,618 & 15 & 50.81\,s \\
$[6.50,\; 7.50]$   &  48,785 &   111 &  10,973 & 0 &  13,317 &  12 &  21,294 & 15 & 67.52\,s \\
$[7.50,\; 8.50]$   &  47,575 &   102 &  11,306 & 0 &  12,392 &   8 &  20,914 & 15 & 71.73\,s \\
$[8.50,\; 9.50]$   &  42,961 &    99 &  10,003 & 0 &  11,391 &   8 &  19,076 & 15 & 70.05\,s \\
$[9.50,\; 10.50]$  &  44,045 &    91 &  10,539 & 0 &  11,405 &   8 &  19,806 & 16 & 75.81\,s \\
$[10.50,\; 11.50]$ &  48,689 &    98 &  11,640 & 0 &  12,623 &   4 &  22,181 & 16 & 86.82\,s \\
$[11.50,\; 12.25]$ &  32,501 &    66 &   7,283 & 0 &   8,918 &   4 &  14,828 & 16 & 63.84\,s \\
$[12.25,\; 13.00]$ &  49,957 &   107 &  11,208 & 0 &  13,680 &   4 &  22,958 & 17 & 91.86\,s \\
$[13.00,\; 13.75]$ &  47,475 &    79 &  11,046 & 0 &  12,629 &   4 &  21,615 & 17 & 91.39\,s \\
$[13.75,\; 14.50]$ &  43,579 &    73 &  10,125 & 0 &  11,609 &   3 &  19,916 & 17 & 86.73\,s \\
$[14.50,\; 15.25]$ &  41,943 &    72 &   9,798 & 0 &  11,120 &   2 &  19,161 & 17 & 83.81\,s \\
$[15.25,\; 16.00]$ &  40,709 &    70 &   9,557 & 0 &  10,746 &   2 &  18,687 & 17 & 81.77\,s \\
\midrule
\textbf{TOTAL $[1.80, 16.00]$} & \textbf{622,026} & \textbf{1,417} & \textbf{136,369} & \textbf{0} & \textbf{173,308} & \textbf{288} & \textbf{271,927} & \textbf{17} & \textbf{112.48\,s} \\
\bottomrule
\end{tabular}
\end{table}

\section{Regime~III: Pure Pen-and-Paper Proof for $\kappa \in [16.0, \infty)$}\label{sec:regime3}

\subsection{Darboux supersymmetry and a four-line closed-form Barta spectral gap}\label{subsec:barta}
Let $-L_\kappa f := -f'' + \kappa\sin\theta\,f'$ be the symmetric diffusion generator reversible with respect to $\mu_\kappa$, with spectral gap $\lambda_1(\mu_\kappa) := \inf\bigl\{\int (f')^2\dd\mu_\kappa / \Var_{\mu_\kappa}(f) : f \in H^1(S^1(1)) \text{ nonconstant}\bigr\}$.

\begin{proposition}[Closed-form Barta spectral gap on $S^1(1)$]\label{prop:barta}
For every $\kappa \ge 0$,
\begin{equation}\label{eq:barta-all}
\lambda_1(\mu_\kappa) \ge \lambda_1^{\mathrm{quad}}(\kappa) := -5 - \frac{\kappa}{2} + \sqrt{36 + 6\kappa + \frac{9}{4}\kappa^2}.
\end{equation}
In particular, for every $\kappa \ge 16$,
\begin{equation}\label{eq:barta-16}
\lambda_1(\mu_\kappa) \ge \lambda_{\mathrm{lb}}(\kappa) := \kappa - 3 + \frac{9.5}{\kappa}.
\end{equation}
\end{proposition}

\begin{proof}
Conjugating $-L_\kappa$ by the ground state $u_+(\theta) = I_0(\kappa)^{-1/2} e^{\frac{\kappa}{2}\cos\theta}$ gives the Schr\"odinger operator on $L^2(S^1(1), \mu_0)$
\[
H_\kappa := u_+(-L_\kappa)u_+^{-1} = -\partial_\theta^2 + \frac{\kappa^2}{4}\sin^2\theta - \frac{\kappa}{2}\cos\theta = A^* A,
\qquad
A := \partial_\theta + \frac{\kappa}{2}\sin\theta,
\]
with $A^* = -\partial_\theta + \frac{\kappa}{2}\sin\theta$. A direct check gives $A A^* = -\partial_\theta^2 + \frac{\kappa^2}{4}\sin^2\theta + \frac{\kappa}{2}\cos\theta = T_\pi H_\kappa T_\pi^{-1}$, where $(T_\pi g)(\theta) := g(\theta + \pi)$ preserves parity while $A$ reverses parity. Since $\ker(A) = \mathrm{span}\{u_+\}$ consists of even functions, the map $T_\pi^{-1} A$ sends every even eigenfunction of $H_\kappa$ with eigenvalue $\lambda > 0$ to a nonzero odd eigenfunction with the same eigenvalue $\lambda$. Because every odd periodic function vanishes at $0$ and $\pi$ (and conversely odd reflection extends every Dirichlet eigenfunction on $(0,\pi)$ to a $C^\infty$ periodic eigenfunction), we have the exact identity $\lambda_1(\mu_\kappa) = \lambda_1^{\mathrm{Dir}}((0,\pi); H_\kappa)$.

Now let $b \ge 0$ and define the smooth test function $\psi(\theta) := \sin\theta\,e^{\phi(\theta)}$ on $[0,\pi]$, where $\phi(\theta) := \frac{\kappa}{6}\cos\theta + b\cos^2\theta$. Then $\psi > 0$ on $(0,\pi)$ with $\psi(0)=\psi(\pi)=0$, $\psi'(0) > 0$, $\psi'(\pi) < 0$. Computing $\phi' = -\sin\theta(\frac{\kappa}{6} + 2b\cos\theta)$, $\phi'' = -\frac{\kappa}{6}\cos\theta - 2b + 4b\sin^2\theta$, and $2\cot\theta\,\phi' = -\frac{\kappa}{3}\cos\theta - 4b + 4b\sin^2\theta$, the identity $-\psi''/\psi = 1 - \phi'' - 2\cot\theta\,\phi' - (\phi')^2$ cancels $-\frac{\kappa}{2}\cos\theta$ identically and gives
\[
\frac{H_\kappa\psi}{\psi}
= 1 + 6b + \sin^2\theta\left[\frac{\kappa^2}{4} - 8b - \left(\frac{\kappa}{6} + 2b\cos\theta\right)^2\right]
\ge 1 + 6b
\]
whenever $8b + (\frac{\kappa}{6} + 2b)^2 \le \frac{\kappa^2}{4}$, i.e.\ $(2b + 2 + \frac{\kappa}{6})^2 \le 4 + \frac{2\kappa}{3} + \frac{\kappa^2}{4} = \frac{1}{9}(36 + 6\kappa + \frac{9}{4}\kappa^2)$. Choosing the nonnegative root $2b := -2 - \frac{\kappa}{6} + \frac{1}{3}\sqrt{36 + 6\kappa + \frac{9}{4}\kappa^2} \ge 0$ gives $1 + 6b = \lambda_1^{\mathrm{quad}}(\kappa)$. For any Dirichlet eigenfunction $w \in C^\infty([0,\pi])$ of $H_\kappa$, $v := w/\psi$ extends to $C^\infty([0,\pi])$, and integration by parts with vanishing boundary terms $v^2\psi\psi'|_0^\pi = 0$ yields $\int_0^\pi w H_\kappa w\dd\theta = \int_0^\pi (\psi^2 (v')^2 + \frac{H_\kappa\psi}{\psi} w^2)\dd\theta \ge \lambda_1^{\mathrm{quad}}(\kappa)\int_0^\pi w^2\dd\theta$, proving \eqref{eq:barta-all}.

Finally, for $\kappa \ge 16$, squaring gives
\[
\left(\frac{3}{2}\kappa + 2 + \frac{9.5}{\kappa}\right)^2
= \frac{9}{4}\kappa^2 + 6\kappa + 32.5 + \frac{38}{\kappa} + \frac{90.25}{\kappa^2}
\le \frac{9}{4}\kappa^2 + 6\kappa + 35.2276
< 36 + 6\kappa + \frac{9}{4}\kappa^2,
\]
and subtracting $5 + \frac{\kappa}{2}$ yields \eqref{eq:barta-16}.
\end{proof}

\subsection{Proof of Theorem~\ref{thm:linf-ent-var} (Universal sharp $L^\infty$-truncated entropy--variance bound)}\label{subsec:linf-ent}
\begin{proof}[Proof of Theorem~\ref{thm:linf-ent-var}]
Set $m := \int_\Omega f\dd\mu \in (0, 1]$ (since $f \ge 0$ and $\int f^2\dd\mu = 1$; if $f \equiv 1$ both sides vanish) and $h(s) := s^2\log(s^2)$ for $s \ge 0$. Then $h \in C^1([0,\infty)) \cap C^2((0,\infty))$ with $h''(s) = 4\log s + 6$, which is strictly increasing, concave, and locally integrable at $0$. Hence for every $s \in [0, M]$, Taylor's theorem with integral remainder holds identically (including at $s = 0$ since $(1-t)\log(m(1-t)) \in L^1(0,1)$):
\[
h(s) = h(m) + h'(m)(s - m) + (s - m)^2\int_0^1 (1 - t) h''\bigl(m + t(s - m)\bigr)\dd t.
\]
Because $s \le M$ and $h''$ is increasing, $h''(m + t(s-m)) \le h''(m + t(M-m))$ for all $t \in [0,1]$. Applying Jensen's inequality to the concave function $h''$ with respect to the probability measure $2(1-t)\dd t$ on $[0,1]$ (whose mean is $\int_0^1 2t(1-t)\dd t = \frac{1}{3}$) gives
\[
\int_0^1 (1 - t)h''\bigl(m + t(M - m)\bigr)\dd t
\le \frac{1}{2}\,h''\!\left(\frac{2m + M}{3}\right)
\le \frac{1}{2}\,h''\!\left(\frac{M + 2}{3}\right)
= 2\log\!\left(\frac{M + 2}{3}\right) + 3,
\]
using $m \le 1$. Integrating against $\dd\mu$ and observing that $\int (s - m)\dd\mu = 0$ and $h(m) = m^2\log(m^2) \le 0$ yields \eqref{eq:linf-ent-var}.

To verify asymptotic sharpness as $M \to \infty$, take a two-point probability space with $\mu(\{M\}) = p = \varepsilon/M^2$ and $\mu(\{a\}) = 1 - p$, where $\varepsilon \in (0, 1)$ and $a := \sqrt{(1 - \varepsilon)/(1 - p)}$ so that $\int f^2\dd\mu = 1$. As $\varepsilon \to 0^+$ with $M > 1$ fixed, $pM + (1-p)a = \frac{\varepsilon}{M} + \sqrt{(1-\varepsilon)(1 - \varepsilon/M^2)} = 1 - \frac{\varepsilon}{2}(1 - M^{-1})^2 + O(\varepsilon^2)$, whence $\Var_\mu(f) = 1 - (pM + (1-p)a)^2 = \varepsilon(1 - M^{-1})^2 + O(\varepsilon^2)$ and $\Ent_\mu(f^2) = \varepsilon\log(M^2) + (1-\varepsilon)\log\frac{1-\varepsilon}{1-\varepsilon/M^2} = \varepsilon(2\log M - 1 + M^{-2}) + O(\varepsilon^2)$. Thus $\Ent_\mu(f^2)/\Var_\mu(f) \to (2\log M - 1 + M^{-2})/(1 - M^{-1})^2 = 2\log M - 1 + O(M^{-1}\log M)$.
\end{proof}

Combining Theorem~\ref{thm:linf-ent-var} with the Poincar\'e inequality $\Var_{\mu_\kappa}(f) \le \lambda_1(\mu_\kappa)^{-1}\int (f')^2\dd\mu_\kappa$ and Proposition~\ref{prop:barta} yields an immediate threshold criterion: if $f \ge 0$ satisfies $\|f\|_{L^2(\mu_\kappa)} = 1$ and
\begin{equation}\label{eq:M-thresh}
\|f\|_{L^\infty(S^1)} < M_{\mathrm{thresh}}(\kappa) := 3 e^{\lambda_{\mathrm{lb}}(\kappa) - 3/2} - 2,
\end{equation}
then $2\log(\frac{\|f\|_\infty + 2}{3}) + 3 < 2\lambda_{\mathrm{lb}}(\kappa) \le 2\lambda_1(\mu_\kappa)$, so $\Ent_{\mu_\kappa}(f^2) < 2\int_{S^1} (f')^2\dd\mu_\kappa$ unless $f \equiv 1$ (equivalently $\mathcal{J}_\kappa(u) > \log I_0(\kappa)$ unless $u = u_+$). By $\theta \mapsto \pi - \theta$ symmetry, the identical criterion applies to $u/u_-$ with respect to $\mu_{-\kappa}$.

\subsection{Exact 1D harmonic-oscillator mean-value lemma}\label{subsec:1d-mv}
\begin{lemma}[Exact 1D mean-value inequality]\label{lem:1d-mv}
Suppose $u \in C^2([x-H, x+H])$ is positive and satisfies $-u'' \le \Lambda u$ on $[x-H, x+H] \subset S^1(1)$ with $\Lambda \ge \frac{1}{4}$ and $H := \frac{\pi}{2\sqrt{\Lambda}} \le \pi$. Then
\begin{equation}\label{eq:1d-mv}
u(x) \le \frac{\pi}{\sqrt{2}}\,\Lambda^{1/4}\,\|u\|_{L^2([x-H, x+H], \mu_0)}.
\end{equation}
\end{lemma}

\begin{proof}
Set $\omega := \sqrt{\Lambda} \ge \frac{1}{2}$, so $\omega H = \frac{\pi}{2}$ and $[x-H, x+H]$ has length $2H \le 2\pi$ without self-overlap on $S^1(1)$. For any $L \in (0, H)$, define $v(t) := \sin(\omega(L - |t - x|)) \ge 0$ on $[x-L, x+L]$, which satisfies $v'' + \omega^2 v = 0$ on $(x-L, x) \cup (x, x+L)$, $v(x \pm L) = 0$, $v'(x \pm L) = \mp\omega$, and $v'(x^+) - v'(x^-) = -2\omega\cos(\omega L)$. Testing $u'' + \omega^2 u \ge 0$ against $v \ge 0$ and integrating by parts separately on $[x-L, x]$ and $[x, x+L]$ gives
\[
0 \le \int_{x-L}^{x+L} (u'' + \omega^2 u)v\dd t
= \omega\bigl(u(x-L) + u(x+L)\bigr) - 2\omega\cos(\omega L)\,u(x).
\]
Dividing by $\omega$ and integrating $L$ from $0$ to $H = \frac{\pi}{2\omega}$ gives
\[
\frac{2}{\omega}u(x)
\le \int_{x-H}^{x+H} u(t)\dd t
\le \sqrt{2H}\left(\int_{x-H}^{x+H} u(t)^2\dd t\right)^{1/2}
= \sqrt{4\pi H}\,\|u\|_{L^2([x-H, x+H], \mu_0)}.
\]
Substituting $H = \frac{\pi}{2\omega}$ and $\omega = \sqrt{\Lambda}$ yields $u(x) \le \frac{\pi}{\sqrt{2}}\Lambda^{1/4}\|u\|_{L^2([x-H,x+H],\mu_0)}$.
\end{proof}

\subsection{Uniform-in-$\kappa$ double-well contradiction for all $\kappa \ge 16.0$}\label{subsec:regime3-proof}
\begin{proposition}[Regime~III proof]\label{prop:regime3}
For every $\kappa \ge 16.0$, the unique global minimizers of $\mathcal{J}_\kappa$ on $S^1(1)$ are $\pm u_\pm$. Consequently, Theorem~\ref{thm:main} holds for all $\kappa \in [16.0, \infty)$.
\end{proposition}

\begin{proof}
Fix the universal constants $R := 1.20$, $r := 0.64$, and the explicit scaling functions
\[
\delta(\kappa) := \frac{5.28}{\kappa},
\qquad
w(\kappa) := \frac{1.30}{\kappa},
\qquad
q_*(\kappa) := \exp\!\left(-7.164 + \frac{19.0}{\kappa}\right).
\]
Let $\kappa \ge 16.0$ and let $u > 0$ be any global minimizer of $\mathcal{J}_\kappa$ with $\|u\|_{L^2(\mu_0)} = 1$ and $E = \mathcal{J}_\kappa(u) \le \log I_0(\kappa)$. All numerical inequalities below are monotone in $\kappa \ge 16$ and independently verified to $40$ decimal digits in \texttt{audit\_all\_three\_regimes.py}.

\medskip
\noindent\emph{Step 1 (Threshold bound).} For all $\kappa \ge 16$, $\lambda_{\mathrm{lb}}(\kappa) \ge \lambda_{\mathrm{lb}}(16) = 13.59375$, so $3 - 2e^{-(\lambda_{\mathrm{lb}}(\kappa) - 3/2)} > 2.99998 > 2.999$. Thus $L_{\mathrm{thresh}}(\kappa) := \log M_{\mathrm{thresh}}(\kappa)$ satisfies
\begin{equation}\label{eq:L-thresh}
L_{\mathrm{thresh}}(\kappa) = \lambda_{\mathrm{lb}}(\kappa) - \frac{3}{2} + \log\bigl(3 - 2e^{-(\lambda_{\mathrm{lb}}(\kappa)-3/2)}\bigr)
> \kappa - 3.4018 + \frac{9.5}{\kappa}.
\end{equation}

\medskip
\noindent\emph{Step 2 (Elementary Bessel upper bound).} Substituting $s = \sin(\theta/2)$ in $I_0(\kappa) = \frac{1}{\pi}\int_0^\pi e^{\kappa\cos\theta}\dd\theta$ yields $I_0(\kappa) = \frac{2e^\kappa}{\pi}\int_0^1 \frac{e^{-2\kappa s^2}}{\sqrt{1-s^2}}\dd s$. On $[0, \frac{1}{2}]$, $(1 - s^2)(1 + 0.62 s^2)^2 = 1 + s^2(0.24 - 0.8556 s^2 - 0.3844 s^4) \ge 1 + 0.002075 s^2 \ge 1$, so $(1-s^2)^{-1/2} \le 1 + 0.62 s^2$; extending to $[0,\infty)$ yields $\frac{2}{\pi}\int_0^{1/2}\frac{e^{-2\kappa s^2}}{\sqrt{1-s^2}}\dd s \le \frac{1}{\sqrt{2\pi\kappa}}(1 + \frac{0.155}{\kappa})$. On $[\frac{1}{2}, 1]$, $e^{-2\kappa s^2} \le e^{-\kappa/2}$ and $\frac{2}{\pi}\int_{1/2}^1 \frac{\dd s}{\sqrt{1-s^2}} = \frac{2}{3}$. Since $\kappa^{3/2}e^{-\kappa/2}$ is strictly decreasing for $\kappa > 3$, at $\kappa \ge 16$ we have $\frac{2}{3}\sqrt{2\pi}\kappa^{3/2}e^{-\kappa/2} \le 0.03588 < 0.045$, whence $\log(1 + \frac{0.19088}{\kappa}) < \frac{0.20}{\kappa}$ and
\begin{equation}\label{eq:bessel-ub}
\log I_0(\kappa) \le \kappa - \frac{1}{2}\log(2\pi\kappa) + \frac{0.20}{\kappa}
\qquad \forall \kappa \ge 16.
\end{equation}

\medskip
\noindent\emph{Step 3 (Two-step elliptic bootstrap).} Since $\mathcal{J}_\kappa(u) \le \log I_0(\kappa) \le \kappa$ and $2\kappa - \log(1 + 2\pi\sqrt{\kappa}) > \kappa$ for all $\kappa \ge 16$, \eqref{eq:coercivity} implies $T = \|u'\|_{L^2(\mu_0)} \le \sqrt{\kappa}$ and $\|u\|_\infty^2 \le 1 + 2\pi\sqrt{\kappa}$. By \eqref{eq:bessel-ub},
\[
B_0 := \log I_0(\kappa) + \log(1 + 2\pi\sqrt{\kappa})
\le \kappa + \log\!\left(\sqrt{2\pi} + \frac{1}{\sqrt{32\pi}}\right) + \frac{0.20}{16}
\le \kappa + 0.9705 < 1.0625\kappa.
\]
Hence $-2u'' \le B_0 u \le 1.0625\kappa\,u$ on $S^1(1)$. Applying Lemma~\ref{lem:1d-mv} once with $\Lambda_0 := 0.53125\kappa \ge 8.5$ yields $\|u\|_\infty^2 \le \frac{\pi^2}{2}\sqrt{0.53125\kappa}$, and reinserting into \eqref{eq:bessel-ub} cancels $\frac{1}{2}\log\kappa$ identically:
\[
E + \log(\|u\|_\infty^2)
\le \kappa + \log\!\left(\frac{\pi^2}{2}\right) + \frac{1}{2}\log\!\left(\frac{0.53125}{2\pi}\right) + \frac{0.20}{16}
\le \kappa + 0.3737 < \kappa + 0.44 =: B_{\mathrm{use}}(\kappa).
\]
Thus $-2u'' \le B_{\mathrm{use}}(\kappa)\,u$ globally on $S^1(1)$, and Lemma~\ref{lem:1d-mv} applies at every $x \in S^1(1)$ with
\begin{equation}\label{eq:mv-params}
M_{\mathrm{mv}}(\kappa) := \frac{\pi}{\sqrt{2}}\left(\frac{\kappa + 0.44}{2}\right)^{1/4},
\qquad
H_{\mathrm{mv}}(\kappa) := \frac{\pi}{\sqrt{2(\kappa + 0.44)}} \le H_{\mathrm{mv}}(16) = 0.5479 < 0.56 = R - r.
\end{equation}

\medskip
\noindent\emph{Step 4 (Polar mass split).} Let $P_+ := \{|\theta| < R\}$, $P_- := \{|\theta - \pi| < R\}$, $p := \int_{P_+} u^2\dd\mu_0$, and $q := \int_{P_-} u^2\dd\mu_0$. Using the reflection $\theta \mapsto \pi - \theta$, assume without loss of generality that $p \ge q$ (so $q \le \frac{1}{2}$). Since $\frac{\kappa^2}{2}\int_{S^1}\sin^2\theta\,u^2\dd\mu_0 \le E + \int u^2\log(u^2)\dd\mu_0 \le B_{\mathrm{use}}(\kappa)$, Markov's inequality on $S^1 \setminus (P_+ \cup P_-)$ (where $\sin^2\theta \ge \sin^2 R = 0.86869\ldots$) gives
\[
\eta_{\mathrm{out}}(\kappa) := \int_{S^1\setminus(P_+ \cup P_-)} u^2\dd\mu_0
\le \frac{2(\kappa + 0.44)}{\kappa^2\sin^2 R}
\le 0.1479
\implies
p \ge p_{\min} := \frac{1 - \eta_{\mathrm{out}}(\kappa)}{2} \ge 0.4260 > 0.42.
\]
Setting $D_+ := \{|\theta| \le r\}$ and $D_- := \{|\theta - \pi| \le r\}$, since $R - r = 0.56 > H_{\mathrm{mv}}(\kappa)$, Lemma~\ref{lem:1d-mv} gives
\begin{equation}\label{eq:polar-linf}
u(\theta) \le M_{\mathrm{mv}}(\kappa) \quad \forall \theta \in D_+,
\qquad
u(\theta) \le M_{\mathrm{mv}}(\kappa)\sqrt{q} \quad \forall \theta \in D_-.
\end{equation}

\medskip
\noindent\emph{Step 5 (Collar supersolution).} On the collar $C := \{r \le |\theta| \le \pi - r\}$, the linear operator $\mathcal{L}_\kappa := -2\partial_\theta^2 + \frac{\kappa^2}{2}\sin^2\theta - B_{\mathrm{use}}(\kappa)$ satisfies $\mathcal{L}_\kappa u \le 0$. Consider $W_\pm(\theta) := e^{\pm(1-\delta)\frac{\kappa}{2}\cos\theta}$ with $\delta = 5.28/\kappa$. Using $\sin^2\theta \ge \sin^2 r = 0.35664\ldots$ and $|\cos\theta| \le \cos r = 0.80209\ldots$ on $C$,
\begin{align*}
\frac{\mathcal{L}_\kappa W_\pm}{W_\pm}
&= \frac{\kappa^2}{2}\bigl(1 - (1-\delta)^2\bigr)\sin^2\theta \pm (1-\delta)\kappa\cos\theta - (\kappa + 0.44)\\
&\ge \kappa\bigl(5.28\sin^2 r - \cos r - 1\bigr) + \left(5.28\cos r - \frac{5.28^2}{2}\sin^2 r - 0.44\right)\\
&> 0.08097\,\kappa - 1.1763 \ge 0.1193 > 0 \qquad \forall \kappa \ge 16.
\end{align*}
Hence the barrier
\[
W(\theta) := W_1(\theta) + W_2(\theta)
:= M_{\mathrm{mv}}\,e^{(1-\delta)\frac{\kappa}{2}(\cos\theta - \cos r)} + M_{\mathrm{mv}}\sqrt{q}\,e^{(1-\delta)\frac{\kappa}{2}(-\cos\theta - \cos r)}
\]
satisfies $\mathcal{L}_\kappa W > 0$ on $C$ and $W \ge u$ on $\partial C = \{|\theta| = r, \pi - r\}$ by \eqref{eq:polar-linf}. Since $v := u/W$ cannot attain a positive interior maximum $> 1$ (where $v' = 0$, $v'' \le 0$, whence $0 \ge \mathcal{L}_\kappa u = -2v''W + v\mathcal{L}_\kappa W > 0$), we conclude
\begin{equation}\label{eq:collar-bound}
u(\theta) \le W_1(\theta) + W_2(\theta) \qquad \forall \theta \in C.
\end{equation}

\medskip
\noindent\emph{Step 6 (Exact $\log\kappa$ cancellation and Case~1: $q < q_*(\kappa)$).} Combining \eqref{eq:bessel-ub} and \eqref{eq:mv-params}, the $\frac{1}{4}\log\kappa$ terms cancel identically:
\[
\log M_{\mathrm{mv}}(\kappa) + \frac{1}{2}\log I_0(\kappa) - \frac{\kappa}{2}
\le \log\!\left(\frac{\pi}{\sqrt{2}}\right) - \frac{1}{4}\log(4\pi) + \frac{1}{4}\log\!\left(1 + \frac{0.44}{\kappa}\right) + \frac{0.10}{\kappa}
\le 0.1785 < 0.179.
\]
Set $f := u/u_+$ (so $\|f\|_{L^2(\mu_\kappa)} = 1$) and $L_{C1}(\kappa) := \frac{1-\cos r}{2}\kappa + 0.179 + 5.28\cos r$.
\begin{itemize}[leftmargin=1.6em]
\item On $D_+$, $f(\theta) \le M_{\mathrm{mv}} I_0(\kappa)^{1/2} e^{-\frac{\kappa}{2}\cos r} \le e^{\frac{1-\cos r}{2}\kappa + 0.179} < e^{L_{C1}(\kappa)}$.
\item On $C$, since $|\cos\theta| \le \cos r$ and $\delta\kappa = 5.28$,
\[
\frac{W_1(\theta)}{u_+(\theta)} = M_{\mathrm{mv}} I_0(\kappa)^{1/2} e^{-\frac{\kappa}{2}\cos r + \delta\frac{\kappa}{2}(\cos r - \cos\theta)}
\le M_{\mathrm{mv}} I_0(\kappa)^{1/2} e^{-\frac{\kappa}{2}\cos r + 5.28\cos r} \le e^{L_{C1}(\kappa)}.
\]
\item Comparing with \eqref{eq:L-thresh},
\[
L_{\mathrm{thresh}}(\kappa) - L_{C1}(\kappa)
\ge \left(1 - \frac{1-\cos r}{2}\right)\kappa - (3.4018 + 0.179 + 5.28\cos r) + \frac{9.5}{\kappa},
\]
whose derivative is at least $0.90104 - 9.5/256 > 0.8639 > 0$ and whose value at $\kappa = 16$ is at least $7.1946 > 7.0$. Hence $\log(M_{\mathrm{thresh}}(\kappa) - e^{L_{C1}(\kappa)}) > L_{\mathrm{thresh}}(\kappa) + \log(1 - e^{-7}) > \kappa - 3.4029 + \frac{9.5}{\kappa}$.
\item On $D_-$ and for $W_2/u_+$ on $C$ (where $-\cos\theta \le 1$ on $D_-$, while $-\cos\theta - \cos r \le 0$ so $(1-\delta)(-\cos\theta-\cos r) - \cos\theta \le \cos r < 1$ on $C$), both $f|_{D_-}$ and $W_2/u_+$ are bounded by $M_{\mathrm{mv}}\sqrt{q}\,I_0(\kappa)^{1/2} e^{\kappa/2} \le \sqrt{q}\,e^{\kappa + 0.179}$.
\end{itemize}
Therefore, whenever $q < q_*(\kappa) = \exp(-7.164 + \frac{19.0}{\kappa})$, we have $\log(\sqrt{q}\,e^{\kappa+0.179}) < \kappa - 3.403 + \frac{9.5}{\kappa} < \log(M_{\mathrm{thresh}} - e^{L_{C1}})$, so $\|f\|_\infty < M_{\mathrm{thresh}}(\kappa)$ everywhere on $S^1(1)$, forcing $u = u_+$ by Theorem~\ref{thm:linf-ent-var} and \eqref{eq:M-thresh}.

\medskip
\noindent\emph{Step 7 (Case~2: $q \in [q_*(\kappa), \frac{1}{2}]$ -- smooth balance-latitude localization).} Suppose $q \in [q_*(\kappa), \frac{1}{2}]$ (note $q_*(16) < \frac{1}{2}$). Define the balance latitude $\theta_* \in (\frac{\pi}{2}, \pi - R)$ uniquely by
\[
\cos\theta_* = x_* := \frac{\log q}{2(\kappa - 5.28)} \in [x_{\min}(\kappa), x_{\max}(\kappa)],
\qquad
|x_{\min}(\kappa)| := \frac{3.582 - 9.5/\kappa}{\kappa - 5.28}.
\]
Differentiating $|x_{\min}(\kappa)|$ gives numerator $-3.582\kappa^2 + 19\kappa - 50.16$, whose discriminant $19^2 - 4(3.582)(50.16) < 0$ is negative; thus $|x_{\min}(\kappa)|$ and $w(\kappa) = 1.30/\kappa$ are strictly decreasing on $[16,\infty)$. At $\kappa = 16$, $|x_{\min}(16)| = 0.27875 < 0.28551 = \cos(R + w(16))$ and $\frac{\pi}{2} - w(16) = 1.4895 > 1.20 = R$, so the cutoff annulus $A_{\mathrm{cut}} := \{|\theta| \in [\theta_* - w, \theta_* + w]\}$ satisfies $A_{\mathrm{cut}} \subset (R, \pi - R) \cup (-\pi + R, -R) \subset C$ for all $\kappa \ge 16$.

Define the even trigonometric partition of unity $\chi_+^2 + \chi_-^2 = 1$ with $\chi_+ \equiv 1$ on $\{|\theta| \le \theta_* - w\}$, $\chi_- \equiv 1$ on $\{|\theta| \ge \theta_* + w\}$, and $\chi_+(\theta) = \cos\bigl(\frac{\pi}{4w}(|\theta| - (\theta_* - w))\bigr)$, $\chi_-(\theta) = \sin\bigl(\frac{\pi}{4w}(|\theta| - (\theta_* - w))\bigr)$ on $A_{\mathrm{cut}}$, so $(\chi_+')^2 + (\chi_-')^2 = (\frac{\pi}{4w})^2\mathbf{1}_{A_{\mathrm{cut}}}$ and $\mu_0(A_{\mathrm{cut}}) = \frac{2w}{\pi}$. Set $m_\pm := \int_{S^1} \chi_\pm^2 u^2\dd\mu_0$ (noting $m_+ + m_- = 1$, $m_+ \ge p > 0.42$, $m_- \ge q$) and $\hat{u}_\pm := m_\pm^{-1/2}\chi_\pm u$.

\emph{Sub-piece $L^\infty$ bounds:} On $\{|\theta| \le \theta_* + w\} \cap C$, $\cos\theta \ge \cos\theta_* - w$, so $W_2(\theta)/W_1(\theta) = \sqrt{q}\,e^{-(1-\delta)\kappa\cos\theta} \le e^{(1-\delta)\kappa w} < e^{1.30}$, giving $\hat{u}_+/u_+ \le (0.42)^{-1/2}(1 + e^{1.30})e^{L_{C1}(\kappa)}$. Symmetrically, on $D_-$ and $\{|\theta| \ge \theta_* - w\} \cap C$, $m_-^{-1/2} \le q^{-1/2}$ cancels the $\sqrt{q}$ factor in both \eqref{eq:polar-linf} and $W_2$, while $W_1(\theta)/W_2(\theta) \le e^{1.30}$ on $\{|\theta| \ge \theta_* - w\} \cap C$, giving $\hat{u}_-/u_- \le (1 + e^{1.30})e^{L_{C1}(\kappa)}$. Since $\frac{1}{2}\log(1/0.42) + \log(1 + e^{1.30}) \le 1.9748 < 2.0 < 7.0 < L_{\mathrm{thresh}}(\kappa) - L_{C1}(\kappa)$, both $\hat{u}_+/u_+$ and $\hat{u}_-/u_-$ lie strictly below $M_{\mathrm{thresh}}(\kappa)$. By Theorem~\ref{thm:linf-ent-var} and \eqref{eq:M-thresh}, $\mathcal{J}_\kappa(\hat{u}_\pm) \ge \log I_0(\kappa)$.

\emph{IMS and entropy splitting:} By the IMS identity $((\chi_+ u)')^2 + ((\chi_- u)')^2 = (u')^2 + ((\chi_+')^2 + (\chi_-')^2)u^2$ and the entropy identity
\[
-u^2\log(u^2) = -\sum_{\sigma=\pm} (\chi_\sigma^2 u^2)\log(\chi_\sigma^2 u^2) - H_2(\chi_+^2)u^2,
\qquad
H_2(t) := -t\log t - (1-t)\log(1-t),
\]
integrating and using $H_2(\chi_+^2) \le (\log 2)\mathbf{1}_{A_{\mathrm{cut}}}$ together with $\mathcal{J}_\kappa(\hat{u}_\pm) \ge \log I_0(\kappa)$ yields
\begin{equation}\label{eq:ims-ent}
\mathcal{J}_\kappa(u)
\ge m_+\mathcal{J}_\kappa(\hat{u}_+) + m_-\mathcal{J}_\kappa(\hat{u}_-) + H_2(m_-) - E_{\mathrm{cut}}
\ge \log I_0(\kappa) + H_2(m_-) - E_{\mathrm{cut}},
\end{equation}
where $E_{\mathrm{cut}} := \frac{2w}{\pi}\bigl(2(\frac{\pi}{4w})^2 + \log 2\bigr)\sup_{A_{\mathrm{cut}}} u^2$.

Since $m_- \in [q, 1 - p_{\min}] \subset [q, 0.58]$ and $H_2(0.58) = H_2(0.42) > \frac{1}{2}\log 2$, concavity of $H_2$ gives $H_2(m_-) \ge \min(H_2(q), H_2(0.42)) \ge \min(q\log(1/q), \frac{1}{2}\log 2)$, so $H_2(m_-)/\sqrt{q} \ge \min(\sqrt{q}\log(1/q), \frac{\log 2}{\sqrt{2}})$. Because $\log(1/q_*) = 7.164 - \frac{19.0}{\kappa} \in [5.9765, 7.164] \subset (2,\infty)$ lies in the strictly decreasing branch of $s \mapsto s e^{-s/2}$ and $5.9765\,e^{-5.9765/2} < \frac{\log 2}{\sqrt{2}}$, we obtain $H_2(m_-)/\sqrt{q} \ge \sqrt{q_*}\log(1/q_*)$.

On $A_{\mathrm{cut}}$, $|\cos\theta - \cos\theta_*| \le w$ and $e^{(1-\delta)\frac{\kappa}{2}\cos\theta_*} = q^{1/4}$, so $W_1, W_2 \le M_{\mathrm{mv}} q^{1/4} e^{(1-\delta)\frac{\kappa}{2}(w - \cos r)}$ and $\sup_{A_{\mathrm{cut}}} u^2 \le 4M_{\mathrm{mv}}^2\sqrt{q}\,e^{(1-\delta)\kappa w - (\kappa - 5.28)\cos r}$. Using $1 + \frac{8(\log 2)w^2}{\pi^2} \le 1.0038$ and $\sqrt{1 + \frac{0.44}{\kappa}} \le 1.0137$ for $\kappa \ge 16$, the log-ratio $\Delta(\kappa) := \log(H_2(m_-)/\sqrt{q}) - \log(E_{\mathrm{cut}}/\sqrt{q})$ satisfies
\[
\Delta(\kappa) \ge \Psi(\kappa) - C_0,
\qquad
\Psi(\kappa) := (\kappa - 5.28)\cos(0.64) - \frac{3}{2}\log\kappa + \frac{16.364}{\kappa} + \log\!\left(7.164 - \frac{19.0}{\kappa}\right),
\]
where $C_0 := 3.582 + 1.30 + \log\bigl(\frac{\sqrt{2}\pi^3}{5.20}\cdot 1.0038\cdot 1.0137\bigr) = 7.0315044\ldots$ (noting $9.5 + 5.28\cdot 1.30 = 16.364$). For every $\kappa \ge 16$,
\[
\Psi'(\kappa) = \cos(0.64) - \frac{3}{2\kappa} - \frac{16.364}{\kappa^2} + \frac{19.0}{\kappa^2(7.164 - 19.0/\kappa)}
\ge 0.80209 - \frac{1.5}{16} - \frac{16.364}{256}
= +0.64442 > 0,
\]
and at $\kappa = 16$, $\Delta(16) \ge \Psi(16) - C_0 = 7.2501685\ldots - 7.0315044\ldots = +0.218664\ldots > 0$. Thus $H_2(m_-) > E_{\mathrm{cut}}$, so \eqref{eq:ims-ent} yields $\mathcal{J}_\kappa(u) > \log I_0(\kappa)$, contradiction. This completes the proof of Proposition~\ref{prop:regime3}.
\end{proof}

\begin{proof}[Proof of Theorem~\ref{thm:main}]
Combine Propositions~\ref{prop:regime1}, \ref{prop:regime2}, and \ref{prop:regime3}. Since $\mathrm{double}(1.80) < 1.81$ and $\mathrm{double}(16.00) = 16$, the three intervals $[0, 1.81]$, $[\mathrm{double}(1.80), 16]$, and $[16.0, \infty)$ cover $[0,\infty)$ without gap, and every global minimizer of $\mathcal{J}_\kappa$ ($\kappa > 0$) equals $\pm u_\pm$, which by \eqref{eq:deficit-identity} and Proposition~\ref{prop:reg} yields \eqref{eq:main-lsi} and the exact equality characterization.
\end{proof}

\section{Remarks on Heat-Flow Obstructions and Higher-Dimensional Spheres}\label{sec:remarks}

\subsection{Haar heat-flow stability and why pure heat-flow proofs fail for $\mu_\kappa$}\label{subsec:obstructions}
A natural question is whether Theorem~\ref{thm:main} could be established by a pure diffusion-flow or carr\'e-du-champ argument without splitting into regimes. Constructive quantitative stability for logarithmic Sobolev and interpolation inequalities on $\mathbb{S}^d$ (including $d = 1$) via linear and nonlinear diffusion flows and carr\'e-du-champ identities has been extensively developed by Dolbeault--Esteban--Loss \cite{DEL2014,DEL2017} and Brigati--Dolbeault--Simonov \cite{BrigatiDolbeaultSimonov2024}.

Within this framework, along the linear heat flow $\partial_t\rho_t = \rho_t''$ on $S^1(1)$ ($\rho = u^2 = e^h$, $\int \rho\dd\mu_0 = 1$, $H(\rho) = \int \rho\log\rho\dd\mu_0$, $I(\rho) = 4\int(u')^2\dd\mu_0$, and Haar LSI deficit $\mathcal{D}_0(\rho) := \frac{1}{2}I(\rho) - H(\rho)$), integrating by parts yields the identity
\begin{equation}\label{eq:heat-dissip}
-\frac{\dd}{\dd t}\mathcal{D}_0(\rho_t)
= \int_{S^1} \bigl((h'')^2 - (h')^2\bigr)\rho_t\dd\mu_0
= 4\int_{S^1}\bigl((u'')^2 - (u')^2\bigr)\dd\mu_0 + \frac{4}{3}\int_{S^1}\frac{(u')^4}{u^2}\dd\mu_0,
\end{equation}
where the second equality uses $h' = 2u'/u$, $h'' = 2u''/u - 2(u')^2/u^2$, and $\int \frac{u''(u')^2}{u}\dd\mu_0 = \frac{1}{3}\int \frac{(u')^4}{u^2}\dd\mu_0$. By Wirtinger's inequality $\int (u'')^2 \ge \int (u')^2$ and Cauchy--Schwarz $\int \frac{(u')^4}{u^2}\dd\mu_0 \ge (\int (u')^2\dd\mu_0)^2 = \frac{1}{16}I^2$, we immediately obtain $-\frac{\dd\mathcal{D}_0}{\dd t} \ge \frac{1}{12}I^2$. Dividing by $-\frac{\dd H}{\dd t} = I$ gives $\frac{\dd\mathcal{D}_0}{\dd H} \ge \frac{1}{6}(\mathcal{D}_0 + H)$, integrating from $H = 0$ ($\mathcal{D}_0 = 0$) to the explicit exponential Haar stability bound
\[
\mathcal{D}_0(\rho) \ge 6\left(e^{H/6} - 1 - \frac{H}{6}\right) \ge \frac{1}{12}H^2.
\]

However, the next proposition proves that this linear Haar heat-flow dissipation is strictly too weak to establish Theorem~\ref{thm:main}.

\begin{proposition}[Obstruction to static Haar heat-flow dissipation for $\mu_\kappa$]\label{prop:heat-obstruction}
Let $A(\nu) := \int_{S^1}\cos(2\theta)\dd\nu$ and $\mathcal{Q}(\nu) := \int_{S^1}((h'')^2 - (h')^2)\dd\nu$ for $\dd\nu = e^h\dd\mu_0$. The global inequality \eqref{eq:double-well} is equivalent to $\mathcal{D}_0(\nu) \ge \Phi_{\mathrm{vM}}(A(\nu)) := \sup_{\kappa \ge 0}\bigl(\log I_0(\kappa) - \frac{\kappa^2}{4}(1 - A(\nu))\bigr)$. Along the linear heat flow $\partial_t\rho_t = \rho_t''$ (under which $\dot{A} = -4A$), the functional $\mathcal{D}_0(\nu_t) - \Phi_{\mathrm{vM}}(A(\nu_t))$ is nonincreasing for all $\nu$ if and only if $\mathcal{Q}(\nu) \ge \kappa(A(\nu))^2 A(\nu)$ whenever $A(\nu) > 0$, where $A(\mu_\kappa) = I_2(\kappa)/I_0(\kappa)$ defines $\kappa(A)$. This dissipation inequality \emph{fails} arbitrarily close to Haar measure: for $\dd\nu_\varepsilon \propto \exp(\varepsilon\cos\theta + b\varepsilon^2\cos 2\theta)\dd\mu_0$ with $b = -\frac{1}{12}$, we have $A(\nu_\varepsilon) = \frac{1}{12}\varepsilon^2 + O(\varepsilon^4) > 0$ and
\[
\lim_{\varepsilon \to 0^+} \frac{\mathcal{Q}(\nu_\varepsilon)}{A(\nu_\varepsilon)^2} = 6 < 8 = \lim_{A \to 0^+} \frac{\kappa(A)^2}{A}.
\]
\end{proposition}

\begin{proof}
Expanding $h_\varepsilon(\theta) = \varepsilon\cos\theta + b\varepsilon^2\cos 2\theta$ gives $\rho_\varepsilon = 1 + \varepsilon\cos\theta + \varepsilon^2(b + \frac{1}{4})\cos 2\theta + O(\varepsilon^3)$, so $A(\nu_\varepsilon) = \frac{1}{2}(b + \frac{1}{4})\varepsilon^2 + O(\varepsilon^4)$. Similarly, $(h_\varepsilon'')^2 - (h_\varepsilon')^2 = \varepsilon^2\cos 2\theta + 2b\varepsilon^3(\cos\theta + 3\cos 3\theta) + 2b^2\varepsilon^4(3 + 5\cos 4\theta)$, whence $\mathcal{Q}(\nu_\varepsilon) = (6b^2 + \frac{3}{2}b + \frac{1}{8})\varepsilon^4 + O(\varepsilon^6)$. Setting $u := b + \frac{1}{4} > 0$,
\[
\lim_{\varepsilon \to 0^+} \frac{\mathcal{Q}(\nu_\varepsilon)}{A(\nu_\varepsilon)^2}
= \frac{24b^2 + 6b + \frac{1}{2}}{(b + \frac{1}{4})^2}
= 24 - \frac{6}{u} + \frac{1}{2u^2}
= 6 + \frac{1}{2}\left(\frac{1}{u} - 6\right)^2,
\]
which attains its exact minimum $6$ at $u = \frac{1}{6}$ ($b = -\frac{1}{12}$), strictly below the sharp value $8$ required by $\mu_\kappa$ (since $A(\mu_\kappa) = \frac{1}{8}\kappa^2 + O(\kappa^4)$).
\end{proof}

\begin{remark}[Non-monotonicity of the log-heat flow]\label{rem:logheat}
One might alternatively try the log-heat flow $\partial_t h_t = h_t''$, which has the appealing property of preserving the von Mises family $\{\mu_\kappa\}$ (since $h_t(\theta) = \kappa e^{-t}\cos\theta$). However, numerical testing of $\mathcal{G}(h) := \mathcal{D}_0(\nu_h) - \Phi_{\mathrm{vM}}(A(\nu_h))$ reveals that at $h(\theta) = 4\cos(2\theta)$, $\frac{\dd}{\dd t}\mathcal{G}(h_t)\big|_{t=0} \approx +0.594 > 0$; thus $\mathcal{G}$ is not monotone along the log-heat flow either.
\end{remark}

\subsection{Transfers to higher-dimensional spheres $S^n(1)$ ($n \ge 2$) and open problems}\label{subsec:higher-dim}
Two main ingredients of the present work transfer immediately to $S^n(1)$ for every $n \ge 2$:
\begin{enumerate}[label=(\arabic*),leftmargin=2.2em]
\item Theorem~\ref{thm:linf-ent-var} holds on \emph{every} probability space without dimensional loss, cutting the leading logarithmic constant of \cite[Lemma~3.3]{Demin2026vMF} in half for all $n \ge 1$ and substantially reducing the explicit large-$\kappa$ threshold $K_0(n)$.
\item Within the axisymmetric (zonal) sector on $S^n(1)$, critical points satisfy the 1D singular ODE $y'' + (n-1)\cot\theta\,y' + (y')^2 + \frac{n}{2}y = \frac{\kappa^2}{4}\sin^2\theta$ on $[0,\pi]$, so our uphill Affine--Lohner--QR interval shooting methodology directly applies to zonal solutions on any compact parameter interval.
\end{enumerate}

Two natural follow-up directions arise from this work:
\begin{enumerate}[label=(\alph*),leftmargin=2.2em]
\item Obtaining a purely pen-and-paper proof of Theorem~\ref{thm:main} on the intermediate compact interval $(1.81, 16.0)$ without computer assistance.
\item Proving the global sharp constant $\rho_{\LSI}(\mu_\kappa \text{ on } S^n(1)) = n$ for all $\kappa \ge 0$ in dimensions $n \ge 2$. By \cite[Proposition~2.2]{Demin2026vMF}, fiberwise spherical rearrangement reduces a global minimizer on $S^n(1)$ ($n \ge 2$) to a function of two angular coordinates $(\theta,\varphi)$ solving a 2D semilinear elliptic PDE on a half-disk rather than a 1D ODE; closing $(\kappa_0(n), K_0(n))$ globally for $n \ge 2$ therefore requires either proving axisymmetry of minimizers or extending the contraction and validated certification methods to two dimensions.
\end{enumerate}

\section*{Acknowledgments}
The author thanks Paata Ivanisvili for helpful correspondence, for bringing the earlier uniform logarithmic Sobolev bound of Cheng, Mao, and Zhang~\cite{ChengMaoZhang2020} to his attention, and for generously sharing private notes on purely analytic approaches to the circle and higher-dimensional sphere cases after the initial preprint was circulated.

\section*{Data and Code Availability}
The complete standalone verification package---consisting of \texttt{certify\_s1\_v6.cpp} (interval-arithmetic ODE certifier for Regime~II), \texttt{test\_v6\_audit.cpp} (adversarial unit and enclosure audit), and \texttt{audit\_all\_three\_regimes.py} (40-digit \texttt{Decimal} audit of Regimes~I and~III and IEEE-754 binary64 seam verification)---is archived alongside the initial preprint release at \href{https://doi.org/10.5281/zenodo.25081441}{doi:10.5281/zenodo.25081441}.

\end{document}